\documentclass[11pt,reqno]{amsart}
\usepackage[T1]{fontenc}
\usepackage{lmodern,amsmath,amssymb,mathtools,mathrsfs,booktabs,array,needspace}
\usepackage[hmargin=1.05in,vmargin=1in]{geometry}
\usepackage{xcolor}
\usepackage[colorlinks=true,linkcolor=blue!45!black,citecolor=blue!45!black,urlcolor=blue!45!black]{hyperref}
\hypersetup{pdftitle={Classification of minimal zero-one reaction networks admitting nondegenerate Hopf bifurcations}}
\newtheorem{theorem}{Theorem}[section]
\newtheorem{lemma}[theorem]{Lemma}
\newtheorem{proposition}[theorem]{Proposition}
\newtheorem{corollary}[theorem]{Corollary}

\newtheorem{question}{Question}
\theoremstyle{definition}
\newtheorem{definition}[theorem]{Definition}
\newtheorem{example}[theorem]{Example}
\theoremstyle{remark}

\numberwithin{equation}{section}
\newcommand{\N}{\mathscr N}
\newcommand{\Y}{\mathscr Y}
\newcommand{\R}{\mathbb R}
\newcommand{\diag}{\operatorname{diag}}
\newcommand{\rank}{\operatorname{rank}}
\newcommand{\iu}{\mathrm{i}}
\newcommand{\diff}{\mathrm{d}}
\newcommand{\Der}{\mathrm{D}}
\newcommand{\xv}{\boldsymbol{x}}
\newcommand{\yv}{\boldsymbol{y}}
\newcommand{\Rea}{\operatorname{Re}}
\newcommand{\one}{\mathbf 1}
\newcommand{\pos}{\mathbb R_{>0}}
\title[Hopf bifurcations in minimal zero-one networks]{Classification of minimal zero-one reaction networks admitting nondegenerate Hopf bifurcations}

\author{Kaizhang Wang}

\author{Bican Xia}

\date{}
\begin{document}
\begin{abstract}
We address the problem of classifying the smallest zero-one mass-action reaction networks that admit a nondegenerate Hopf bifurcation at a positive steady state.
The smallest zero-one networks admitting a Hopf bifurcation have four species, five reactions and stoichiometric rank four.
In this paper, we combine algebraic criteria with computations to give a classification of networks of this size according to whether they admit a nondegenerate Hopf bifurcation.
Up to relabeling of species and reactions, exactly $73{,}552$ of the $3{,}213{,}813$ networks admitting a positive steady state admit a transverse Hopf point.
Among these networks, we determine all attainable criticalities for $64{,}340$ networks.
Specifically, $64{,}062$ admit both supercritical and subcritical Hopf bifurcations, $117$ admit only supercritical Hopf bifurcations and $161$ admit only subcritical Hopf bifurcations.
For each of the remaining $9{,}212$ networks, we establish the occurrence of one criticality, while the attainability of the other remains open.
Existing inheritance results allow us to infer the occurrence of nondegenerate Hopf bifurcations of the same criticality in larger networks obtained by suitable enlargements of the minimal networks identified here.
\end{abstract}
\maketitle
\vspace{-\baselineskip}

\section{Introduction}\label{sec:intro}
This work is motivated by the existence problem of oscillations in biochemical reaction networks, which play a fundamental role in transduction in cellular systems~\cite{CFM, Hilioti}.
Understanding how such oscillations arise and which features of the underlying reaction networks are responsible for their occurrence has long been a central problem in mathematical biology~\cite{Clarke,Goodwin,Qiao}.
One important mechanism for the onset of oscillations is a Hopf bifurcation, through which a family of periodic solutions emerges from a steady state as a parameter varies~\cite{Errami,Hopf,Kuz}.
For reaction networks governed by mass-action kinetics, the study of small networks admitting Hopf bifurcations is particularly motivated by recent inheritance results~\cite{Bosc,BBHinherit}.
These results establish that, under suitable conditions, enlarging a reaction network by adding species or reactions preserves its capacity to undergo a nondegenerate Hopf bifurcation of the same criticality.
Consequently, identifying the smallest networks admitting such bifurcations provides a means of establishing their occurrence in entire families of larger networks.
This naturally leads to the following question.

\begin{question}\label{q:smallest}
Within a given class of mass-action reaction networks, which are the smallest networks that admit a nondegenerate Hopf bifurcation at a positive steady state?
\end{question}

At a nondegenerate Hopf bifurcation, a simple conjugate pair of eigenvalues of the Jacobian restricted to the stoichiometric subspace crosses the imaginary axis transversely, and the first Lyapunov coefficient $l_1$ is nonzero~\cite{Kuz}.
It is supercritical if $l_1<0$ and subcritical if $l_1>0$.
For bimolecular networks, in which each complex contains at most two molecules counted with multiplicity, the authors of~\cite{BB} answered Question~\ref{q:smallest} and classified the minimal networks by their attainable criticalities.
Each of these minimal networks contains a complex consisting of two molecules of the same species.
We consider the same problem for \emph{zero-one networks}, in which every stoichiometric coefficient in a reactant or product complex is either zero or one.
The authors of~\cite{TW} proved that the smallest such networks admitting Hopf bifurcations have four species, five reactions and stoichiometric rank four. We use \emph{minimal} to denote zero-one networks of this size.
The classification of the minimal networks admitting nondegenerate Hopf bifurcations and the determination of their attainable criticalities remained open.

Zero-one networks arise naturally in a wide variety of biochemical models of cell signaling, including those of cell cycle regulation, hybrid histidine kinase signaling, and multisite phosphorylation~\cite{CFM,OSTT,TelekFeliu}.
The classification presents three difficulties. First, even at this minimum size, $3{,}213{,}813$ networks admit a positive steady state, up to relabeling of species and reactions.
Second, the existence of a transverse Hopf point does not, in general, guarantee the existence of a nondegenerate Hopf bifurcation~\cite{BB}.
Third, excluding a criticality requires ruling out the corresponding sign of $l_1$ over the entire set of transverse Hopf points.

The main contribution of this paper is an answer to Question~\ref{q:smallest} for zero-one networks.
We establish a necessary and sufficient condition for a minimal zero-one network to admit a transverse Hopf point (Theorem~\ref{thm:regular}) and show that exactly $73{,}552$ natural equivalence classes satisfy this condition (Theorem~\ref{thm:main}).
Our main result (Theorem~\ref{thm:nondegenerate}) establishes that a minimal zero-one network admits a nondegenerate Hopf bifurcation at a positive steady state if and only if it admits a transverse Hopf point.
Moreover, in each such network, a nondegenerate Hopf bifurcation can be induced by varying a single rate constant while keeping the other four fixed.
We further determine the attainable criticalities of Hopf bifurcations for $64{,}340$ of these classes (Theorem~\ref{thm:criticality} and Table~\ref{tab:l1final}).
Specifically, at least $64{,}062$ classes admit both supercritical and subcritical Hopf bifurcations, whereas $117$ classes admit only supercritical Hopf bifurcations and $161$ classes admit only subcritical Hopf bifurcations. For each of the remaining \(9{,}212\) classes, one criticality is known to occur, while the attainability of the other remains open.

To establish these results, we first enumerate, up to row and column permutations, the stoichiometric matrices whose kernels contain a strictly positive vector (Section~\ref{sec:matrices}).
For each representative, we exploit its symmetries to enumerate the inequivalent choices of the reactant matrix (Section~\ref{sec:compatible}).
The one-dimensional kernel of the stoichiometric matrix determines the steady-state flux up to a positive scalar multiple.
This allows us to express the third Hurwitz determinant as a polynomial in the reciprocal steady-state concentrations and to exclude most networks by examining its coefficients (Section~\ref{sec:coeff}).
We then test for regular positive zeros (Sections~\ref{sec:exist}--\ref{sec:count}).
For each class admitting a transverse Hopf point, we isolate a simple positive root of a univariate section of this polynomial and use interval arithmetic to verify that the first Lyapunov coefficient is nonzero at the corresponding point (Section~\ref{sec:l1witness}).
Finally, we normalize the Hopf frequency to one and reduce the determination of criticality to a constrained polynomial sign problem (Section~\ref{sec:signpoly}).
To establish both criticalities, we seek two transverse Hopf points at which $l_1$ has opposite signs (Section~\ref{sec:newton}).
To exclude one criticality, we derive polynomial inequalities that guarantee a strict sign for $l_1$ throughout the set of spectral Hopf points (Section~\ref{sec:bernstein}).

The rest of this paper is organized as follows.
In Section~\ref{sec:background}, we introduce the notation and basic definitions.
In Section~\ref{sec:enum}, we enumerate the networks up to natural equivalence, and in Section~\ref{sec:spectral}, we identify those that admit a transverse Hopf point.
In Sections~\ref{sec:lyap} and~\ref{sec:criticality}, we address nondegeneracy and criticality, respectively.
In Section~\ref{sec:conclusion}, we discuss the results and describe three open problems.
Appendices~\ref{app:exceptional}--\ref{app:sign} give the nonnegativity certificates used in Section~\ref{sec:residual}, the enumeration data, and the details of the sign analysis for the first Lyapunov coefficient, respectively.

\section{Preliminaries}\label{sec:background}

In Section~\ref{sec:networks}, we recall the basic notions of chemical reaction networks and mass-action kinetics~\cite{Feinberg,TW}.
In Section~\ref{sec:reduction}, we recall the factorization of the Jacobian matrix and introduce the Hurwitz determinants associated with its characteristic polynomial.
In Section~\ref{sec:lyapformula}, we define spectral and transverse Hopf points and recall the role of the first Lyapunov coefficient in determining the nondegeneracy and criticality of Hopf bifurcations.

Vectors are columns unless otherwise indicated. Vector inequalities are componentwise, and $\pos^d$ denotes the strictly positive orthant in $\R^d$. For a vector $u$, write $\diag(u)$ for the diagonal matrix with diagonal $u$. The symbols $I$, $\one$ and $\iu$ denote the identity matrix, the all-ones vector and the imaginary unit, respectively. A prime denotes differentiation with respect to the argument of a univariate function. We use $(\cdot)^\top$ for transpose, $\|\cdot\|$ for the Euclidean norm and $\Rea$ for the real part. We write $\Der_u$ for the derivative with respect to $u$, $\nabla_u$ for the gradient of a scalar function and $\partial_{u_j}$ for the partial derivative with respect to $u_j$.

\subsection{Reaction networks and mass-action kinetics}\label{sec:networks}
A chemical reaction network with $s$ species $X_1,\ldots,X_s$ and $m$ reactions is specified by nonnegative integer stoichiometric coefficients $\alpha_{ij}$ and $\beta_{ij}$. With rate constants $\kappa_j>0$, the reactions take the form
\begin{equation}\label{eq:reactions}
 \sum_{i=1}^s\alpha_{ij}X_i\xrightarrow{\kappa_j}
 \sum_{i=1}^s\beta_{ij}X_i,\qquad j=1,\ldots,m.
\end{equation}
The two sides of the arrow, called the reactant and product complexes, must be distinct. The reactant matrix $\Y=(\alpha_{ij})$ and the stoichiometric matrix $\N=(n_{ij})$, with $n_{ij}=\beta_{ij}-\alpha_{ij}$, have rows indexed by species and columns indexed by reactions. The pair $(\N,\Y)$ specifies the network since the product matrix is $\N+\Y=(\beta_{ij})$. The \emph{stoichiometric subspace} is $\mathcal S=\operatorname{im}\N\subseteq\R^s$. Its dimension, $\rank\N$, is the stoichiometric rank.

Let $\kappa=(\kappa_1,\ldots,\kappa_m)^\top$ and let $\xv=(x_1,\ldots,x_s)^\top\in\R_{\geq0}^s$ be the concentration vector at time $t$. Under mass-action kinetics~\cite{HJ}, the vector field $\mathcal F=(\mathcal F_1,\ldots,\mathcal F_s)^\top$ and reaction rate vector $v=(v_1,\ldots,v_m)^\top$ are given by
\begin{equation}\label{eq:mass}
 \frac{\diff \xv}{\diff t}=\mathcal F(\kappa,\xv)=\N v(\kappa,\xv),\qquad
 v_j(\kappa,\xv)=\kappa_j\prod_{i=1}^s x_i^{\alpha_{ij}}.
\end{equation}
The positive stoichiometric compatibility class through $\xv\in\pos^s$ is $(\xv+\mathcal S)\cap\pos^s$.

For fixed $\kappa$, a \emph{steady state} is a concentration vector $\xv^*$ satisfying $\mathcal F(\kappa,\xv^*)=0$. It is positive if $\xv^*\in\pos^s$. A network \emph{admits a positive steady state} if such a steady state exists for some $\kappa>0$. We call $v(\kappa,\xv^*)$ the \emph{steady-state flux}. The \emph{flux cone} consists of all nonnegative vectors in $\ker\N$.

\subsection{Jacobian matrices and Hurwitz determinants}\label{sec:reduction}

For $\kappa\in\pos^m$ and $\xv\in\pos^s$, the \emph{Jacobian matrix} of the mass-action vector field $\mathcal F$ in~\eqref{eq:mass} with respect to $\xv$ is
\[
 J(\kappa,\xv)
 :=\Der_{\xv}\mathcal F(\kappa,\xv)
 =\left(\frac{\partial\mathcal F_i(\kappa,\xv)}
 {\partial x_j}\right)_{1\le i,j\le s}.
\]
For a positive vector $u$, write $u^{-1}$ for its componentwise reciprocal. Differentiating \eqref{eq:mass} gives
\[
 J(\kappa,\xv)
 =\N \diag(v(\kappa,\xv))\Y^\top \diag(\xv^{-1}).
\]
A positive steady state $\xv^*$ at rate constants $\kappa^*\in\pos^m$ is said to be \emph{nondegenerate} if the restriction
\(
 J(\kappa^*,\xv^*)|_{\mathcal S}
 \colon\mathcal S\to\mathcal S
\)
is nonsingular. In particular, if $\rank\N=s$, this condition is equivalent to
$\det J(\kappa^*,\xv^*)\ne0$.

For $M\in\R^{d\times d}$, write its characteristic polynomial as
\[
 \psi_M(\zeta)
 :=\det(\zeta I-M)
 =\zeta^d+b_1\zeta^{d-1}+\cdots+b_d.
\]
A \emph{principal submatrix} of $M$ is obtained by selecting the same nonempty index set for the rows and columns. Its determinant is the corresponding \emph{principal minor}. We enclose the index set in square brackets, so $M[\{i,j\}]$ selects rows and columns $i,j$.

For $j\in\{1,\ldots,n\}$, write $\widehat j=\{1,\ldots,n\}\setminus\{j\}$, retaining the original order. For a vector $u$ of length $n$, $u_{\widehat j}$ omits entry $j$. For a matrix $M$ with $n$ columns, $M_{\widehat j}$ omits column $j$. If $M$ is square, $M[\widehat j]$ omits both row $j$ and column $j$.

\begin{definition}
\label{def:hurwitz}
Let $p(\zeta)=b_0\zeta^d+b_1\zeta^{d-1}+\cdots+b_d\in\R[\zeta]$ with $b_0\ne0$. Set $b_j=0$ for $j<0$ or $j>d$.
For $1\le k\le d$, \emph{$k$th Hurwitz matrix} of $p$ as the $k\times k$ matrix
\[
 H_k(p)=
 \begin{pmatrix}
 b_1     & b_0     & 0       & 0       & 0       & \cdots & 0\\
 b_3     & b_2     & b_1     & b_0     & 0       & \cdots & 0\\
 b_5     & b_4     & b_3     & b_2     & b_1     & \cdots & 0\\
 \vdots  & \vdots  & \vdots  & \vdots  & \vdots  & \ddots & \vdots\\
 b_{2k-1}& b_{2k-2}& b_{2k-3}& b_{2k-4}& b_{2k-5}& \cdots & b_k
 \end{pmatrix},
\]
where, for $1\le i,j\le k$, the $(i,j)$th entry is $(H_k(p))_{ij}=b_{2i-j}$.
The \emph{$k$th Hurwitz determinant} of $p$ is $\Delta_k(p):=\det H_k(p)$.
\end{definition}

For a characteristic polynomial $\psi_M$ we have $b_0=1$.
For simplicity, we write $H_k$ and $\Delta_k$ in place of
$H_k(\psi_M)$ and $\Delta_k(\psi_M)$, respectively, whenever
the underlying characteristic polynomial is clear from the context.

\subsection{Hopf bifurcations, transversality, and criticality}\label{sec:lyapformula}

Let $\mathcal V_\tau\colon\R^s\to\R^s$ be a vector field depending smoothly on the state $\xv\in\R^s$ and a scalar parameter $\tau\in\R$. Consider the system
\begin{equation}\label{eq:hopf-system}
 \frac{\diff\xv}{\diff t}=\mathcal V_\tau(\xv).
\end{equation}
Fix $\tau_0\in\R$ and a steady state $\xv^*$ of \eqref{eq:hopf-system} at $\tau_0$. Suppose there is a smooth branch $\tau\mapsto\xv(\tau)$ with $\xv(\tau_0)=\xv^*$ and $\mathcal V_\tau(\xv(\tau))=0$ near $\tau_0$. By the implicit function theorem, such a branch exists locally and is unique if $\Der_{\xv}\mathcal V_{\tau_0}(\xv^*)$ is nonsingular.

A \emph{Hopf bifurcation} is a local bifurcation in which a family of small-amplitude periodic solutions emerges from a branch of steady states~\cite{Kuz}.
Suppose that at $\tau_0$ the Jacobian $\Der_{\xv}\mathcal V_{\tau_0}(\xv^*)$ has a simple pair of eigenvalues $\pm\iu\omega$ with $\omega>0$ and all other eigenvalues have nonzero real parts. Along the steady-state branch, let $\nu_+(\tau)$ denote the eigenvalue of $\Der_{\xv}\mathcal V_\tau(\xv(\tau))$ satisfying $\nu_+(\tau_0)=\iu\omega$.
If the pair crosses the imaginary axis transversely, that is,
\begin{equation*}
 \left.\frac{\diff}{\diff\tau}\Rea\nu_+(\tau)\right|_{\tau=\tau_0}
 \ne0,
\end{equation*}
then the Hopf bifurcation theorem~\cite{GL} yields a local branch of nonconstant periodic solutions bifurcating from $(\tau_0,\xv^*)$.

For the mass-action system~\eqref{eq:mass}, fix a nondegenerate positive steady state $\xv^*$ at $\kappa^*\in\pos^m$. We apply these conditions within the stoichiometric compatibility class of $\xv^*$.

\begin{definition}\label{def:spectral-hopf}
The pair $(\kappa^*,\xv^*)$ is a \emph{spectral Hopf point} if $J(\kappa^*,\xv^*)|_{\mathcal S}$ has a simple pair of eigenvalues $\pm\iu\omega$ with $\omega>0$ and all its other eigenvalues have nonzero real parts.
\end{definition}

Let $\kappa(\tau)$ be a smooth curve of positive rate constants with $\kappa(\tau_0)=\kappa^*$, and let $\xv(\tau)$ be the corresponding steady-state branch in the same compatibility class with $\xv(\tau_0)=\xv^*$. At a spectral Hopf point, we use $\nu_+(\tau)$ for the eigenvalue branch of $J(\kappa(\tau),\xv(\tau))|_{\mathcal S}$ through $\iu\omega$.

\begin{definition}\label{def:transverse-hopf}
A spectral Hopf point $(\kappa^*,\xv^*)$ is a \emph{transverse Hopf point} if there exists such a curve along which the derivative of $\Rea\nu_+(\tau)$ at $\tau_0$ is nonzero.
\end{definition}

In particular, a transverse crossing is induced by varying a
\emph{single rate constant} $\kappa_j$ if $\tau=\kappa_j$ and
$\kappa_k=\kappa_k^*$ for all $k\ne j$ along the parameter curve.

A Hopf bifurcation at a transverse Hopf point is said to be
\emph{nondegenerate} if the first Lyapunov coefficient $l_1$ is nonzero.
It is called \emph{supercritical} if $l_1<0$ and
\emph{subcritical} if $l_1>0$~\cite{Kuz}.
On the center manifold, the bifurcating periodic orbits are locally attracting in the supercritical case and repelling in the subcritical case. In the supercritical case, if all remaining eigenvalues have negative real parts, these orbits are orbitally asymptotically stable within the stoichiometric compatibility class.
A reaction network \emph{admits} a Hopf bifurcation of a specified
type if such a bifurcation occurs for some choice of positive rate
constants, positive steady state, and parameter curve.

\section{Enumeration of minimal zero-one networks admitting a positive steady state}\label{sec:enum}

In this section, we enumerate the minimal zero-one reaction networks
that admit a positive steady state up to natural equivalence.
The authors of~\cite{JT} developed an algorithm for classifying
zero-one networks by their steady-state ideals. In their setting,
two networks are equivalent if their steady-state ideals in
$\mathbb Q(\kappa)[\xv]$ coincide after relabeling the species and
reactions, with the rate constants relabeled accordingly.
The classification of Hopf bifurcations requires information about
the local dynamics near positive steady states. In general, equality
of steady-state ideals does not guarantee that the corresponding
Jacobian matrices have the same eigenvalues.
We therefore adopt a notion of equivalence, called
\emph{natural equivalence}, which coincides with the notion of
network isomorphism in~\cite{BB}.

Recall from Section~\ref{sec:networks} that the stoichiometric matrix $\N$ and the reactant matrix $\Y$ specify the network. A permutation matrix has one $1$ in each row and column and zeros elsewhere.

\begin{definition}\label{def:natural}
Two networks $(\N_1,\Y_1)$ and $(\N_2,\Y_2)$ with $s$ species and $m$ reactions are \emph{naturally equivalent} if there exist permutation matrices $\mathbf{P}\in\R^{s\times s}$ and $\mathbf{U}\in\R^{m\times m}$ such that
\[
 (\N_2,\Y_2)=(\mathbf{P}\N_1 \mathbf{U},\mathbf{P}\Y_1 \mathbf{U}).
\]
Here $\mathbf{P}$ permutes species (rows) and $\mathbf{U}$ permutes reactions (columns).
\end{definition}

Recall from Section~\ref{sec:intro} that minimal zero-one networks have four species, five reactions and stoichiometric rank four, so $\mathcal S=\R^4$. Call a pair $(\N,\Y)$ \emph{compatible} if $\rank\N=4$, both $\Y$ and $\N+\Y$ belong to $\{0,1\}^{4\times5}$, and $\ker\N$ contains a strictly positive vector. The last condition is equivalent to the existence of a positive steady state. Indeed, if $\xv^*>0$ is a steady state, then the steady-state flux $v(\kappa,\xv^*)$ is a positive vector in $\ker\N$ by \eqref{eq:mass}. Conversely, given $v>0$ with $\N v=0$, taking $\kappa=v$ makes $\xv^*=\one$ a steady state.

Since the kernel condition involves only $\N$, we first enumerate stoichiometric matrices and then generate compatible reactant matrices, as in~\cite{JT}.
Here we use primitive positive kernel vectors to construct one stoichiometric matrix $\N$ from each orbit under row and column permutations (Section~\ref{sec:matrices}). For each fixed $\N$, we count the possible completions $\Y$ up to the automorphisms of $\N$ (Section~\ref{sec:compatible}).

\subsection{Stoichiometric matrices up to row and column permutations}\label{sec:matrices}

A prescribed positive kernel vector restricts every row of $\N$ to a hyperplane. To obtain a finite list of possible vectors, we first consider matrices with one more column than row. For $d\ge1$ put
\[
 \mathcal M_d=\{\N \in\{-1,0,1\}^{d\times(d+1)}:\rank \N=d,\ \ker \N \cap\pos^{d+1}\ne\varnothing\}.
\]
The kernel of each $\N\in\mathcal M_d$ is a line. An integer vector is \emph{primitive} if its entries have greatest common divisor one. Recall from Section~\ref{sec:reduction} that $\N_{\widehat j}$ omits column $j$ of $\N$. Define the signed maximal minors by
\[
 \chi_j=(-1)^{j+1}\det\N_{\widehat j},\qquad j=1,\ldots,d+1.
\]
\begin{lemma}\label{lem:kernelbound}
Each $\N\in\mathcal M_d$ has a unique primitive positive kernel vector $r=(r_1,\ldots,r_{d+1})^\top$. Its entries satisfy $1\le r_j\le\lfloor d^{d/2}\rfloor$ for $1\le j\le d+1$.
\end{lemma}
\begin{proof}
Place any row of $\N$ above $\N$. The resulting determinant is zero because a row is repeated. Expanding along the first row shows that $(\chi_1,\ldots,\chi_{d+1})^\top\in\ker\N$. Full row rank ensures that at least one $\chi_j$ is nonzero. The kernel is spanned by a strictly positive vector, so the $\chi_j$ are all nonzero and have the same sign. The primitive positive kernel vector is therefore given by
\[
 r_j=\frac{|\chi_j|}{\gcd(|\chi_1|,\ldots,|\chi_{d+1}|)},\qquad 1\le j\le d+1.
\]
Each row of a maximal square submatrix has norm at most $\sqrt d$. Hadamard's inequality~\cite{Had} gives $r_j\le|\chi_j|\le d^{d/2}$.
\end{proof}

For $d=4$ the bound is $16$. Permuting columns lets us arrange $r$ in nondecreasing order. Before imposing primitivity there are $\binom{20}{5}=15{,}504$ multisets of five entries from $\{1,\ldots,16\}$.

For general $d$, fix a sorted primitive positive integer vector $r$ satisfying the bound in Lemma~\ref{lem:kernelbound}. Its entries determine the set of possible rows
\[
 S(r)=\{a^\top:a\in\{-1,0,1\}^{d+1}\setminus\{0\},\ a^\top r=0\}.
\]
A matrix of full row rank with kernel spanned by $r$ requires $d$ independent rows in $S(r)$. We discard $r$ if $S(r)$ fails to span the hyperplane orthogonal to $r$. Otherwise we consider {every} $d$-element subset of $S(r)$, listing its rows in increasing lexicographic order.
This ordering accounts for all row permutations. Since $\N r=0$ and $r_{d+1}>0$, the last column of $\N$ is a linear combination of the first $d$. Thus $\N$ has full row rank if and only if the first $d$ columns form a nonsingular matrix.

Sorting $r$ need not determine the column order. Columns corresponding to equal entries of $r$ can still be permuted. These permutations form the stabilizer
\[
 \operatorname{Stab}(r)=\{\mathbf{U}:\mathbf{U}\text{ is a permutation matrix and }\mathbf{U}r=r\}.
\]
The group order is the product, over the distinct entries of $r$, of the factorials of their multiplicities. Compare matrices lexicographically, reading their entries row by row. For each $\mathbf{U}\in\operatorname{Stab}(r)$, minimizing $\mathbf{P}\N \mathbf{U}$ over all row permutations $\mathbf{P}$ puts the rows of $\N \mathbf{U}$ in increasing lexicographic order. Retain $\N$ precisely when
\[
 \N=\min_{\mathbf{U}\in\operatorname{Stab}(r)}\,\min_{\mathbf{P}} \mathbf{P}\N \mathbf{U}.
\]
We call the resulting matrix \emph{canonical}.

\begin{theorem}\label{thm:enum}
With the bound in Lemma~\ref{lem:kernelbound}, the construction above produces precisely one representative of each equivalence class in $\mathcal M_d$ under row and column permutations.
\end{theorem}
\begin{proof}
Every retained matrix has full row rank by the determinant test and annihilates a strictly positive vector. Conversely, take any $\N\in\mathcal M_d$. Permute its columns to sort the primitive positive kernel vector $r$ from Lemma~\ref{lem:kernelbound}. The bound ensures that this $r$ occurs in the enumeration. Full row rank makes the rows distinct, so they form a $d$-element subset of $S(r)$ that survives the determinant test. Thus the construction reaches the orbit of $\N$.

For uniqueness, suppose that $\N$ and $\mathbf{P}\N\mathbf{U}$ both have sorted primitive positive kernel vectors. Their vectors are $r$ and $\mathbf{U}^\top r$, respectively. Since two sorted permutations of the same vector coincide, $\mathbf{U}^\top r=r$. Multiplication by $\mathbf{U}$ gives $\mathbf{U}r=r$, so $\mathbf{U}\in\operatorname{Stab}(r)$. Conversely, each stabilizer permutation followed by row sorting produces another matrix in the same orbit. The lexicographic minimum over this finite set is unique.
\end{proof}

For $d=4$ the construction yields $22{,}155$ canonical matrices. Table~\ref{tab:enum} in Appendix~\ref{app:comparison} gives the intermediate counts and statistics of the primitive positive kernel vectors. A \emph{matrix number} identifies a canonical stoichiometric matrix in this list. A \emph{class number} identifies a natural equivalence class in the \hyperlink{supplementary-material}{supplementary list} for Theorem~\ref{thm:nondegenerate}.

To count completions, we examine the symmetries of the matrix shared by classes $1$, $2$ and $3$.

\begin{example}\label{ex:matrix}
For $r=\one\in\pos^5$, each row in $S(r)$ contains either one $1$ and one $-1$ or two of each, so $|S(r)|=5\cdot4+\binom52\binom32=50$. Four such rows give canonical matrix $36$ in our list,
\begin{equation}\label{eq:matrix36}
 \N_0=\begin{pmatrix}
 -1&-1&0&1&1\\
 -1&-1&1&0&1\\
 -1& 0&0&0&1\\
 -1& 0&0&1&0
 \end{pmatrix}.
\end{equation}
The first four columns have determinant $1$. The counts of $-1$ and $1$ in the five columns are $(4,0)$, $(2,0)$, $(0,1)$, $(0,2)$ and $(0,3)$, so any relabeling preserving $\N_0$ fixes every column. It also fixes every row since the rows are distinct.
\end{example}

\subsection{Counting completions up to natural equivalence}\label{sec:compatible}

Fix a canonical $\N=(n_{ij})$. Recall from Section~\ref{sec:networks} that the reactant and product matrices are $\Y=(\alpha_{ij})$ and $\N+\Y$, respectively. The zero-one condition on both matrices gives
\begin{equation}\label{eq:compat}
 \alpha_{ij}=\begin{cases}1,&n_{ij}=-1,\\0,&n_{ij}=1,\\0\text{ or }1,&n_{ij}=0.\end{cases}
\end{equation}
We call a choice of $\Y$ satisfying \eqref{eq:compat} a \emph{completion} of $\N$. When $n_{ij}=0$, species $X_i$ may occur on both sides of reaction $j$ or on neither side. Only the first choice contributes a factor $x_i$ to the rate of reaction $j$.

Before relabeling, each zero entry of $\N$ doubles the number of completions in \eqref{eq:compat}. Each row of $\N$ contains both a positive and a negative entry, since it is nonzero and orthogonal to a strictly positive kernel vector. Thus there are at most three free entries per row and at most $2^{12}$ completions. No column can vanish, and no two columns can coincide. Either event would give a nonzero kernel vector supported on at most two coordinates, whereas the one-dimensional kernel is spanned by a strictly positive vector.
For $\N_0$ in Example~\ref{ex:matrix}, the eight free entries give $2^8=256$ inequivalent completions because only the identity relabeling preserves $\N_0$. For other matrices, symmetries can identify distinct completions. The next lemma justifies testing one representative per orbit.

Under the relabeling in Definition~\ref{def:natural}, the concentrations and rate constants of the first network transform as $\xv\mapsto\mathbf{P}\xv$ and $\kappa\mapsto\mathbf{U}^\top\kappa$, respectively.

\begin{lemma}\label{lem:transfer}
For two naturally equivalent networks, the relabeling gives a bijection between their sets of pairs $(\kappa,\xv^*)$ consisting of positive rate constants and a positive steady state. Corresponding steady states satisfy the same spectral and transversality conditions, including transversality under variation of a single rate constant. At corresponding spectral Hopf points, the first Lyapunov coefficients have the same sign. In particular, naturally equivalent networks admit the same criticalities.
\end{lemma}
\begin{proof}
The relabeling is invertible. By \eqref{eq:mass}, it sends the reaction rate vector $v(\kappa,\xv)$ of the first network to $\mathbf{U}^\top v(\kappa,\xv)$ in the second. At the relabeled concentrations and rate constants, the vector field of the second network is therefore
\[
 \N_2\mathbf{U}^\top v(\kappa,\xv)=\mathbf{P}\N_1v(\kappa,\xv).
\]
Thus steady states correspond bijectively, and varying one rate constant amounts to varying its counterpart. Differentiation shows that the Jacobians are conjugate by $\mathbf{P}$, which maps the first stoichiometric subspace onto the second. The same orthogonal change of coordinates transports the eigenvectors and multilinear maps in \eqref{eq:l1}, preserving their normalizations and the value of $l_1$.
\end{proof}

By Theorem~\ref{thm:enum}, distinct canonical matrices have inequivalent completions. For fixed $\N$, we count completions up to the action of the automorphism group of $\N$, consisting of the permutation pairs
\[
 \operatorname{Aut}(\N)=\{(\mathbf{P},\mathbf{U}):\mathbf{P}\N \mathbf{U}=\N\}.
\]
The action is $\Y\mapsto\mathbf{P}\Y\mathbf{U}$, with the second factor composed in reverse order. For each column permutation at most one row permutation restores $\N$, since the rows are distinct. The orbits are precisely the natural equivalence classes over $\N$. We retain the lexicographically least member of each orbit, reading entries row by row.

To check the orbit count independently, we apply Burnside's lemma~\cite{vLW}. For $(\mathbf{P},\mathbf{U})\in\operatorname{Aut}(\N)$, let $\operatorname{cyc}(\mathbf{P},\mathbf{U})$ count the cycles, including fixed points, of the induced permutation of the free positions $(i,j)$ with $n_{ij}=0$.

\begin{proposition}\label{prop:burnside}
The number of completions of $\N$ up to natural equivalence is
\begin{equation}\label{eq:burnside}
 \frac1{|\operatorname{Aut}(\N)|}\sum_{(\mathbf{P},\mathbf{U})\in\operatorname{Aut}(\N)}2^{\operatorname{cyc}(\mathbf{P},\mathbf{U})}.
\end{equation}
\end{proposition}
\begin{proof}
An automorphism preserves the forced entries. It fixes a completion precisely when its free entries are constant on each cycle. Each cycle allows two choices, so $(\mathbf{P},\mathbf{U})$ fixes $2^{\operatorname{cyc}(\mathbf{P},\mathbf{U})}$ completions. Burnside's lemma gives the stated orbit count.
\end{proof}

Summing \eqref{eq:burnside} over the canonical matrices gives $3{,}213{,}813$ natural equivalence classes admitting a positive steady state. Direct enumeration of the orbit minima gives the same total. Table~\ref{tab:aut} in Appendix~\ref{app:comparison} records the group orders. By Lemma~\ref{lem:transfer}, we may work with one representative per class. All subsequent network counts refer to these classes.

\section{Networks admitting a transverse Hopf point}\label{sec:spectral}

A necessary condition for
a network to admit a nondegenerate Hopf bifurcation is that it admits
a transverse Hopf point. Therefore, to classify the minimal zero-one
networks admitting nondegenerate Hopf bifurcations, we first need to
determine which of the networks enumerated in Section~\ref{sec:enum}
admit a transverse Hopf point. By Definitions~\ref{def:spectral-hopf}
and~\ref{def:transverse-hopf}, this requires us to study the eigenvalues
of the Jacobian matrix restricted to the stoichiometric subspace and
their variation along branches of positive steady states. Since each
network under consideration has four species and stoichiometric rank
four, its stoichiometric subspace is $\R^4$. Hence, it suffices to
consider the characteristic polynomial of the full Jacobian matrix.

In Section~\ref{sec:coeff}, we express the third Hurwitz determinant
as a polynomial in the reciprocal steady-state concentrations and
characterize the existence of a transverse Hopf point in terms of its
regular positive zeros (Theorem~\ref{thm:regular}).
In Section~\ref{sec:exist}, we derive existence and exclusion criteria
using the principal minors of the core matrix.
In Section~\ref{sec:residual}, we settle the remaining cases using
univariate sections and nonnegativity certificates.
Finally, in Section~\ref{sec:count}, we establish the classification
theorem (Theorem~\ref{thm:main}) and illustrate how to induce a
transverse crossing by varying a single rate constant
(Example~\ref{ex:crossing}).

\subsection{Regular positive zeros of the third Hurwitz determinant}\label{sec:coeff}

Steady-state fluxes play a central role in stoichiometric network analysis~\cite{Clarke}. Convex coordinates for these fluxes have been used to detect Hopf bifurcations~\cite{Errami} and to rule them out in simplified models of double phosphorylation~\cite{CFM}.

Fix a compatible pair $(\N,\Y)$. Recall from Section~\ref{sec:networks} that the flux cone is the nonnegative part of $\ker\N$. By Lemma~\ref{lem:kernelbound}, it is the ray generated by the primitive positive kernel vector $r$.

At a positive steady state $\xv^*$, write the steady-state flux as $v(\kappa,\xv^*)=\lambda r$ with $\lambda>0$. Let $h=(h_1,\ldots,h_4)^\top$ denote the reciprocal steady-state concentrations, so $h_i=1/x_i^*$. Specializing the flux parametrization in~\cite{TW} to this single ray gives the core matrix
\begin{equation}\label{eq:Q}
 Q:=\N \diag(r)\Y^\top=(q_{ij}).
\end{equation}
Substituting the steady-state flux into the Jacobian factorization of Section~\ref{sec:reduction} gives
\begin{equation}\label{eq:J}
 J_*(h,\lambda):=J(\kappa,\xv^*)=\lambda Q\diag(h).
\end{equation}
Conversely, for each $(h,\lambda)\in\pos^4\times\pos$, \eqref{eq:mass} gives the steady state and rate constants
\begin{equation}\label{eq:recover}
 x_i^*=h_i^{-1},\qquad
 \kappa_j=\lambda r_j\prod_{i=1}^4 h_i^{\alpha_{ij}}.
\end{equation}
The factor $\lambda$ scales every eigenvalue by the same positive number. From now on, $\omega$ denotes the frequency of the pair $\pm\iu\omega$ at $\lambda=1$. The frequency at steady-state flux $\lambda r$ is $\lambda\omega$.

A change in one $h_i$ may change several rate constants in \eqref{eq:recover}. To find a single rate constant whose variation induces a transverse crossing, we need to transfer derivatives between the two sets of parameters. In~\cite{BB}, the authors characterize nondegeneracy of positive steady states in full-rank networks with one more reaction than species. We state their criterion in our coordinates and record the parameter map used below.

\begin{lemma}\label{lem:coord}
The following three conditions are equivalent.
\begin{enumerate}
\item $\det Q\ne0$.
\item The matrix $[\Y^\top\mid-\one]$ obtained by appending the column $-\one$ to $\Y^\top$ has rank five.
\item For every $\kappa\in\pos^5$, the system has exactly one positive steady state, which is nondegenerate.
\end{enumerate}
Under these conditions, \eqref{eq:recover} gives an invertible affine map from $(\log h,\log\lambda)$ to $\log\kappa$, with logarithms taken componentwise.
\end{lemma}
\begin{proof}
Since $\ker(\N \diag(r))=\operatorname{span}\{\one\}$, $Q$ is singular exactly when some nonzero $u$ satisfies $\Y^\top u\in\operatorname{span}\{\one\}$. This is equivalent to singularity of $[\Y^\top\mid-\one]$. We take logarithms in $v(\kappa,\xv^*)=\lambda r$ to obtain
\[
 [\Y^\top\mid-\one]\begin{pmatrix}\log \xv^*\\\log\lambda\end{pmatrix}
 =\log r-\log\kappa.
\]
If the matrix on the left is invertible, the solution is unique for every positive $\kappa$, and \eqref{eq:J} is nonsingular. If it is singular, either the equation is inconsistent or every solution belongs to a nontrivial affine family. In either case, all positive steady states are degenerate because $Q$ is singular. Since $\log h=-\log \xv^*$, the same equation reads
\[
 \log\kappa=\log r+\Y^\top\log h+(\log\lambda)\one.
\]
The linear part differs from $[\Y^\top\mid-\one]$ only in the sign of the last column.
\end{proof}

More generally, since the image of $J$ lies in $\mathcal S$, its characteristic polynomial is that of $J|_{\mathcal S}$ times $\zeta^{s-\rank\N}$. Thus $\det(J|_{\mathcal S})$ is the sum of the principal minors of $J$ of order $\rank\N$. By Section~\ref{sec:reduction}, each is the corresponding minor of $\N\diag(v)\Y^\top$ times a distinct monomial in the reciprocal steady-state concentrations. For fixed positive $v\in\ker\N$, these concentrations vary freely as the rate constants vary according to \eqref{eq:mass}. Hence all positive steady states are degenerate precisely when all these minors of $\N\diag(v)\Y^\top$ vanish for every such $v$~\cite{TWZ}. Here the sole minor of order four is $\lambda^4\det Q$.

Right multiplication by $\diag(h)$ scales column $i$ of $Q$ by $h_i$, so each principal minor of $Q\diag(h)$ is a constant times a product of distinct coordinates of $h$. For $1\le k\le4$, let $b_k(h)$ be the coefficient of $\zeta^{4-k}$ in $\psi_{J_*(h,1)}(\zeta)$. We omit the argument $h$ when it is clear. Recall from Section~\ref{sec:reduction} that $Q[\widehat i]$ omits row and column $i$. For $1\le i,j\le4$ with $i\ne j$, set
\begin{equation}\label{eq:minors}
 \delta_i=-q_{ii},\quad p_{ij}=\det Q[\{i,j\}],\quad
 c_i=-\det Q[\widehat i],\quad d_Q=\det Q.
\end{equation}
We use $p_{ji}=p_{ij}$ for $i\ne j$ and list pairs in the order $(12,13,14,23,24,34)$. For any four-vector $u$, put $\Pi(u)=\prod_{i=1}^4u_i$. The principal-minor formula gives
\begin{equation}\label{eq:coeffs}
 \begin{aligned}
 b_1&=\sum_i\delta_i h_i,& b_2&=\sum_{i<j}p_{ij}h_ih_j,\\
 b_3&=\sum_i c_i\prod_{j\ne i}h_j,& b_4&=d_Q\Pi(h).
 \end{aligned}
\end{equation}

To apply the Hurwitz criterion, we need the signs of $b_1$ and $b_1b_2-b_3$. For zero-one networks, the authors of~\cite{TW} bounded the moduli of the off-diagonal entries in each row of the flux-dependent matrix by the modulus of the diagonal entry and proved the nonnegativity of the second-order principal minors and certain cubic expressions. We give a short proof for $Q$, using full row rank and the positive flux to obtain $\delta_i>0$.

\begin{lemma}\label{lem:structure}
For every compatible pair $(\N,\Y)$, one has
\begin{equation}\label{eq:bounds}
 \delta_i>0,\qquad |q_{ij}|\le\delta_i,\qquad p_{ij}\ge0.
\end{equation}
For distinct $i,j,k$, define
\begin{equation}\label{eq:T}
 T_{ijk}=2\delta_i\delta_j\delta_k+q_{ij}q_{jk}q_{ki}+q_{ik}q_{kj}q_{ji}.
\end{equation}
Then $T_{ijk}$ is nonnegative and symmetric in its three indices.
\end{lemma}
\begin{proof}
From \eqref{eq:compat} and \eqref{eq:Q},
\[
 q_{ii}=-\sum_{a:n_{ia}=-1}r_a=-\delta_i.
\]
Since row $i$ of $\N$ is nonzero and $r>0$, $\N r=0$ implies $\sum_{a:n_{ia}=1}r_a=\delta_i>0$. Every $q_{ij}$ is the sum of a subset of the signed weights $n_{ia}r_a$, hence belongs to $[-\delta_i,\delta_i]$. Consequently $p_{ij}=\delta_i\delta_j-q_{ij}q_{ji}\ge0$. Each of the two directed cycle products in \eqref{eq:T} is bounded below by $-\delta_i\delta_j\delta_k$, so $T_{ijk}\ge0$.
\end{proof}

For $1\le k\le4$, write $\Delta_k(h)=\Delta_k(\psi_{J_*(h,1)})$ for the Hurwitz determinants of Definition~\ref{def:hurwitz} and set $\Delta(h)=\Delta_3(h)$. Suppressing $h$ gives
\begin{equation}\label{eq:hurwitz}
 \Delta_1=b_1,\quad \Delta_2=b_1b_2-b_3,\quad
 \Delta_3=b_3\Delta_2-b_1^2b_4,\quad \Delta_4=b_4\Delta_3.
\end{equation}
Lemma~\ref{lem:structure} gives $\Delta_1>0$. To specialize the expansion in~\cite{TW} to a single flux ray, we group the terms of $\Delta_2$ by the number of distinct variables and obtain
\begin{equation}\label{eq:d2}
 \Delta_2=\sum_{i<j}p_{ij}h_ih_j(\delta_i h_i+\delta_j h_j)
 +\sum_{i<j<k}T_{ijk}h_ih_jh_k.
\end{equation}
For $\{i,j,k,l\}=\{1,2,3,4\}$, the coefficient of $h_ih_jh_k$ in $b_1b_2$ is $\delta_i p_{jk}+\delta_j p_{ik}+\delta_k p_{ij}$ by \eqref{eq:coeffs}. Expanding $c_l=-\det Q[\widehat l]$ and using \eqref{eq:T} gives
\begin{equation}\label{eq:tripleidentity}
 T_{ijk}=\delta_i p_{jk}+\delta_j p_{ik}+\delta_k p_{ij}-c_l.
\end{equation}
All coefficients of $\Delta_2$ are nonnegative. In particular, if $\Delta_2(h)=0$ at any $h>0$, then every $p_{ij}$ and $T_{ijk}$ vanishes, whence every $c_l=0$ by \eqref{eq:tripleidentity}. Thus $b_3(h)\ne0$ implies $\Delta_2(h)>0$, as also follows from~\cite{TW}.

Along a smooth branch of nondegenerate steady states in dimension four, a transverse crossing with the other two eigenvalues in the open left half-plane is equivalent to $b_4,\Delta_1,\Delta_2>0$ and a simple zero of $\Delta_3$ in the varying parameter~\cite{Liu,Yang}. See also~\cite{TW}.

We call a positive zero of $\Delta$ \emph{regular} if $\nabla_h\Delta\ne0$ there and \emph{singular} otherwise.

For full-rank networks with $n$ species and $n+1$ reactions, the authors of~\cite{BB} consider a nondegenerate positive steady state with a pair of nonzero purely imaginary eigenvalues and all other eigenvalues in the open left half-plane. They characterize transversality by the nonvanishing of the gradient of a determinant with respect to the steady-state concentrations. For $n=4$ and flux $r$, this determinant is the product of the six pairwise sums of the eigenvalues of $J_*(h,1)$. Expanding the product gives $\Delta(h)$ by~\eqref{eq:hurwitz}, and passing from $\xv^*$ to $h$ preserves regularity. Here we use the zero-one structure to deduce the spectral conditions from $d_Q>0$ and $\Delta(h)=0$. At a regular zero, we show that varying one rate constant suffices for a transverse crossing.

\begin{theorem}\label{thm:regular}
A compatible pair $(\N,\Y)$ admits a transverse Hopf point if and only if
\begin{equation}\label{eq:regular}
 d_Q>0,\qquad \exists h\in\pos^4:\quad \Delta(h)=0,\quad \nabla_h\Delta(h)\ne0.
\end{equation}
At every positive zero of $\Delta$ with $d_Q>0$, the Jacobian has a simple pair of nonzero purely imaginary eigenvalues and the remaining eigenvalues have negative real parts. If such a zero is regular, one can vary a single rate constant to obtain a transverse crossing.
\end{theorem}
\begin{proof}
If $J_*(h,1)$ has eigenvalues $\pm\iu\omega$ with $\omega>0$, its characteristic polynomial factors as
\[
 \psi_{J_*(h,1)}(\zeta)=(\zeta^2+\omega^2)(\zeta^2+b_1\zeta+b_4/\omega^2).
\]
Comparing coefficients gives $b_3=b_1\omega^2>0$ and $\Delta_2=b_1b_4/\omega^2$. Since $b_3\ne0$, the argument following \eqref{eq:tripleidentity} gives $\Delta_2>0$, so $b_4>0$ and $d_Q>0$. Since $b_1>0$, the second factor has both roots in the open left half-plane. Substitution in \eqref{eq:hurwitz} gives $\Delta=0$.

Conversely, suppose $d_Q>0$ and $\Delta(h)=0$ at $h>0$. From \eqref{eq:hurwitz},
\[
 b_3\Delta_2=b_1^2b_4>0.
\]
Since $\Delta_2\ge0$, both $b_3$ and $\Delta_2$ are positive. Consequently
\begin{equation}\label{eq:factor}
 \psi_{J_*(h,1)}(\zeta)=\left(\zeta^2+\frac{b_3}{b_1}\right)
 \left(\zeta^2+b_1\zeta+\frac{b_1b_4}{b_3}\right).
\end{equation}
The purely imaginary roots are simple, and the remaining roots have negative real parts. The determinant of $J_*(h,1)$ is positive, so Lemma~\ref{lem:coord} applies.

Since $J_*(h,\lambda)=\lambda J_*(h,1)$, the coefficient of $\zeta^{4-k}$ becomes $\lambda^k b_k(h)$. Hence \eqref{eq:hurwitz} gives
\[
 \Delta_3(\psi_{J_*(h,\lambda)})=\lambda^6\Delta(h).
\]
At $\Delta=0$ the gradient of this determinant in $(\log h,\log\lambda)$ is $(\lambda^6 \diag(h)\nabla_h\Delta,0)$. The invertible affine change of coordinates in Lemma~\ref{lem:coord} preserves the nonvanishing of the gradient. Hence a regular zero gives a nonzero partial derivative with respect to some $\log\kappa_j$ and thus with respect to $\kappa_j$, with the other rate constants fixed.

Conversely, at a singular zero the chain rule gives a vanishing derivative along every smooth curve of rate constants. The Hurwitz criterion stated above now proves the equivalence.
\end{proof}

For a compatible pair with $d_Q>0$, define
\begin{equation}\label{eq:hopfset}
 \mathcal Z=\{h\in\pos^4:\Delta(h)=0\},\qquad
 \mathcal H=\{h\in\mathcal Z:\nabla_h\Delta(h)\ne0\}.
\end{equation}

Up to the positive time scale $\lambda$, $\mathcal Z$ parametrizes all spectral Hopf points and $\mathcal H$ parametrizes the transverse ones (Theorem~\ref{thm:regular}).

The signs of $b_3$ and $b_4$ at a spectral Hopf point give a first exclusion test.
\begin{corollary}\label{cor:first}
A necessary condition for a transverse Hopf point is
\begin{equation}\label{eq:first}
 d_Q>0\quad\text{and}\quad \max_{1\le i\le4} c_i>0.
\end{equation}
\end{corollary}
\begin{proof}
The first condition is part of Theorem~\ref{thm:regular}. At a positive zero of $\Delta$ with $d_Q>0$, we have $b_3>0$, so \eqref{eq:coeffs} gives $c_i>0$ for at least one index.
\end{proof}

The polynomial $\Delta$ is homogeneous of degree six and has degree at most three in each variable. We can fix any one $h_i=1$ by a common rescaling. At a zero of $\Delta$, Euler's identity $\sum_i h_i\partial_{h_i}\Delta=6\Delta$ shows that if all derivatives in the free coordinates vanish, then so does the derivative in the fixed coordinate. The normalization therefore preserves regularity.

A nonzero directional derivative at a zero forces $\Delta$ to take both signs nearby. Hence a transverse Hopf point requires $\Delta$ to have coefficients of both signs. We reduce the test for nonnegativity of the $38$ possible coefficients to fourteen inequalities.

The four $c_i$ control the monomials that omit a variable. The others are divisible by $\Pi(h)$. Denote the coefficients of $h_i^2\Pi(h)$ and $h_ih_j\Pi(h)$ by $K_i$ and $L_{ij}$, respectively. For each $i$, put
\begin{equation}\label{eq:K}
 K_i=\delta_i\left(\sum_{j\ne i}p_{ij}c_j-\delta_i d_Q\right)
\end{equation}
and, for $i<j$ with $\{k,l\}=\{1,2,3,4\}\setminus\{i,j\}$, define
\begin{equation}\label{eq:L}
 \begin{aligned}
 L_{ij}={}&p_{ij}(\delta_i c_i+\delta_j c_j)
       +T_{ijk}c_k+T_{ijl}c_l-2\delta_i\delta_j d_Q\\
 ={}&\frac{\delta_j}{\delta_i}K_i+\frac{\delta_i}{\delta_j}K_j
   +p_{ij}(\delta_k c_k+\delta_l c_l)-2c_kc_l.
 \end{aligned}
\end{equation}
Set $L_{ji}=L_{ij}$. The second expression in \eqref{eq:L} follows from \eqref{eq:tripleidentity}.

\begin{theorem}\label{thm:coeff}
For a core matrix $Q$ of a compatible pair satisfying Lemma~\ref{lem:structure}, every coefficient of $\Delta$ is nonnegative if and only if
\begin{equation}\label{eq:14}
 c_i\ge0\ (1\le i\le4),\qquad K_i\ge0\ (1\le i\le4),\qquad L_{ij}\ge0\ (i<j).
\end{equation}
If \eqref{eq:first} holds, at least one coefficient of $\Delta$ is strictly positive. Hence failure of \eqref{eq:14} is equivalent, under \eqref{eq:first}, to the coexistence of a positive and a negative coefficient.
\end{theorem}
\begin{proof}
Expanding $\Delta=b_3\Delta_2-b_1^2b_4$ using \eqref{eq:coeffs} and \eqref{eq:d2} gives the four exponent patterns in Table~\ref{tab:coeff}. The indices $i,j,k,l$ are distinct. The last column counts all possible monomials of each pattern, including those with zero coefficients. The first two patterns omit index $l$ and arise only from multiplying $c_lh_ih_jh_k$ by terms of $\Delta_2$ supported on $\{i,j,k\}$.

If $c_l<0$, the seven coefficients supported on its complement cannot all be nonnegative. Indeed, vanishing of all their nonnegative factors would give $p_{ij}=p_{ik}=p_{jk}=T_{ijk}=0$, contradicting $c_l\ne0$ by \eqref{eq:tripleidentity}. The same reasoning shows that $c_l>0$ produces a positive coefficient. Hence the $28$ coefficients supported on exactly three variables are nonnegative if and only if all $c_l\ge0$. Collecting the coefficients of the remaining ten monomials in $b_3\Delta_2-b_1^2b_4$ gives exactly $K_i$ and $L_{ij}$. This proves both assertions.
\end{proof}

\begin{table}[htbp]
\centering\small
\caption{Coefficients of $\Delta$ by exponent pattern.}\label{tab:coeff}
\begin{tabular}{@{}lll r@{}}
\toprule
Exponent pattern & Monomial & Coefficient & Number\\\midrule
$(3,2,1,0)$ & $h_i^3h_j^2h_k$ & $\delta_i p_{ij}c_l$ & 24\\
$(2,2,2,0)$ & $h_i^2h_j^2h_k^2$ & $T_{ijk}c_l$ & 4\\
$(3,1,1,1)$ & $h_i^2\Pi(h)$ & $K_i$ & 4\\
$(2,2,1,1)$ & $h_ih_j\Pi(h)$ & $L_{ij}$ & 6\\\bottomrule
\end{tabular}
\end{table}

We call a natural equivalence class a \emph{candidate class} if it satisfies \eqref{eq:first} and violates at least one inequality in \eqref{eq:14}. This leaves $82{,}578$ candidate classes on $9{,}736$ canonical stoichiometric matrices. The presence of coefficients of both signs alone does not ensure a regular positive zero.

\subsection{Existence and exclusion criteria based on principal minors}\label{sec:exist}

Recall from \eqref{eq:minors} that $c_i=-\det Q[\widehat i]$ and $d_Q=\det Q$. For a candidate class, we distinguish two cases. If some $c_i<0$, then \eqref{eq:first} gives another $c_j>0$. If all $c_i\ge0$, a negative coefficient must occur among the $K_i$ or $L_{ij}$ of \eqref{eq:K} and \eqref{eq:L}. A change of sign alone does not imply a regular zero, as a cubic with a triple root illustrates.

In the first case, relabel the species so that $c_1>0$ and $c_2<0$. We let the reciprocal steady-state concentrations $h_1$ and $h_2$ tend to zero together by setting $h=(\varepsilon\theta_{\mathrm r},\varepsilon,1,1)^\top$ with $\varepsilon,\theta_{\mathrm r}>0$. The ratio $\theta_{\mathrm r}=h_1/h_2$ determines the balance between the two leading terms of $b_3$. For the expansion of $b_1$ and $\Delta_2$ in $\varepsilon$, set $\delta_{34}=\delta_3+\delta_4$ and
\[
 \Gamma_1=\delta_3 p_{13}+\delta_4 p_{14}+T_{134},\qquad
 \Gamma_2=\delta_3 p_{23}+\delta_4 p_{24}+T_{234}.
\]

\begin{theorem}\label{thm:mixed}
If $d_Q>0$ and $\min_i c_i<0<\max_i c_i$, then the network admits a transverse Hopf point.
\end{theorem}
\begin{proof}
For the above choice of $h$, \eqref{eq:coeffs} gives, as $\varepsilon\to0^+$,
\[
 b_1=\delta_{34}+O(\varepsilon),\quad
 b_3=\varepsilon(c_1+c_2\theta_{\mathrm r})+\varepsilon^2\theta_{\mathrm r}(c_3+c_4),\quad
 b_4=d_Q\varepsilon^2\theta_{\mathrm r}.
\]
If $p_{34}>0$, then $\Delta_2=\delta_{34}p_{34}+O(\varepsilon)$ and
\[
 \frac{\Delta(\varepsilon \theta_{\mathrm r},\varepsilon,1,1)}{\varepsilon}
 =\delta_{34}p_{34}(c_1+c_2\theta_{\mathrm r})+O(\varepsilon).
\]
The polynomial on the left extends smoothly to $\varepsilon=0$, where it has a simple positive root $\theta_{\mathrm r}=-c_1/c_2$. By the implicit function theorem, a simple positive root in $\theta_{\mathrm r}$ persists for sufficiently small $\varepsilon>0$.

If $p_{34}=0$, the constant term of $\Delta_2$ vanishes.
Both $\Gamma_1$ and $\Gamma_2$ are strictly positive. For instance, if $\Gamma_1=0$, each nonnegative term is zero, so \eqref{eq:tripleidentity} and $p_{34}=0$ imply $c_2=0$, a contradiction. The proof for $\Gamma_2$ uses $c_1\ne0$. From \eqref{eq:d2}, $\Delta_2=\varepsilon(\Gamma_1\theta_{\mathrm r}+\Gamma_2)+O(\varepsilon^2)$, and therefore
\[
 \frac{\Delta(\varepsilon \theta_{\mathrm r},\varepsilon,1,1)}{\varepsilon^2}
 =(c_1+c_2\theta_{\mathrm r})(\Gamma_1\theta_{\mathrm r}+\Gamma_2)-\delta_{34}^2 d_Q \theta_{\mathrm r}+O(\varepsilon).
\]
At $\varepsilon=0$ the right side is quadratic in $\theta_{\mathrm r}$, with positive constant $c_1\Gamma_2$ and negative leading coefficient $c_2\Gamma_1$. Its roots have opposite signs and the positive root is simple. The implicit function theorem applies again.

In both cases, for sufficiently small $\varepsilon>0$ the extended polynomial has a simple positive root in $\theta_{\mathrm r}$. At this root its derivative with respect to $\theta_{\mathrm r}$ is nonzero. Since $h_1=\varepsilon\theta_{\mathrm r}$ and the other $h_i$ are fixed, $\partial_{h_1}\Delta\ne0$. Theorem~\ref{thm:regular} proves the claim.
\end{proof}

Theorem~\ref{thm:mixed} settles $28{,}368$ candidate classes. For the remaining $54{,}210$ we have $c_i\ge0$ for every $i$. To determine whether a negative coefficient can make $\Delta$ negative, we let one reciprocal steady-state concentration dominate the others. Define
\begin{equation}\label{eq:theta}
 \Theta_i=\delta_i\left[\left(\sum_{j\ne i}\sqrt{p_{ij}c_j}\right)^2-\delta_i d_Q\right].
\end{equation}
Recall that $\Pi(h)=\prod_jh_j$ and that $h_{\widehat i}$ omits $h_i$. For the limit as $h_i\to\infty$, set
\begin{equation}\label{eq:phi}
 \Phi_i(h_{\widehat i})=\delta_i\left(\sum_{j\ne i}p_{ij}h_j\right)
 \left(\sum_{k\ne i}\frac{c_k}{h_k}\right)-\delta_i^2 d_Q.
\end{equation}
By \eqref{eq:coeffs} and \eqref{eq:hurwitz},
\[
 \frac{\Delta(h)}{\Pi(h)}=\left(\sum_j\frac{c_j}{h_j}\right)\Delta_2(h)-d_Q b_1(h)^2.
\]
The coefficient of $h_i^2$ in $\Delta_2$ is $\delta_i\sum_{j\ne i}p_{ij}h_j$ by \eqref{eq:d2}. Thus, with $h_{\widehat i}$ fixed,
\begin{equation}\label{eq:limit}
 \lim_{h_i\to\infty}\frac{\Delta(h)}{\Pi(h)h_i^2}=\Phi_i(h_{\widehat i}).
\end{equation}
By Cauchy--Schwarz, $\Phi_i\ge\Theta_i$. For indices with $p_{ij}c_j>0$, equality in the Cauchy--Schwarz step is attained by $h_j=\sqrt{c_j/p_{ij}}$. If $p_{ij}>0=c_j$, let $h_j$ tend to zero, and if $p_{ij}=0<c_j$, let it tend to infinity. Indices with both coefficients zero contribute nothing. Thus
\begin{equation}\label{eq:inf}
 \inf_{h_{\widehat i}>0}\Phi_i=\Theta_i.
\end{equation}

When $\Theta_i<0$, a regular zero of $\Phi_i$ can be obtained by finding a direction in which $\Phi_i$ grows. The next criterion uses a positive coefficient of a ratio $h_j/h_k$ to supply such a direction.

\begin{theorem}\label{thm:dominant}
Suppose $d_Q>0$ and $c_i\ge0$ for all $i$. If, for some index $i$,
\begin{equation}\label{eq:dom}
 \Theta_i<0\quad\text{and}\quad p_{ij}c_k>0
 \quad\text{for some distinct }j,k\ne i,
\end{equation}
then the network admits a transverse Hopf point.
\end{theorem}
\begin{proof}
By \eqref{eq:inf}, $\Phi_i$ is negative at some positive point. Use the coordinates $\log h_j$ for $j\ne i$. Then
\[
 \Phi_i=\delta_i\sum_{j,k\ne i}p_{ij}c_k\exp(\log h_j-\log h_k)-\delta_i^2 d_Q.
\]
All exponential coefficients are nonnegative, so this is a convex function of $\log h_{\widehat i}$. The second condition of \eqref{eq:dom} guarantees a direction along which at least one positive exponential term tends to infinity. Starting at a negative point and following this direction, the function has a zero at a positive distance. Convexity implies that its directional derivative at the zero is strictly positive (it is at least the positive secant slope from the starting point). Thus $\Phi_i$ has a regular zero in the positive variables $h_{\widehat i}$.

With $\varepsilon=1/h_i$, the function $\Delta(h)/(\Pi(h)h_i^2)$ is a polynomial in $\varepsilon$ with coefficients smooth for $h_{\widehat i}>0$, because $\deg_{h_i}\Delta\le3$. At $\varepsilon=0$ it equals $\Phi_i$. The implicit function theorem extends a regular zero of $\Phi_i$ to a regular zero of this rescaled polynomial for sufficiently small positive $\varepsilon$. Its prefactor is strictly positive, so the resulting zero of $\Delta$ is regular. Apply Theorem~\ref{thm:regular}.
\end{proof}

The next example compares the two existence criteria for networks that differ only in the presence of $X_4$ on both sides of the third reaction.

\begin{example}\label{ex:mixed}
For the matrix $\N_0$ in Example~\ref{ex:matrix}, we have $r=\one$ and hence $Q=\N_0\Y^\top$.

\emph{(i) Class $2$.} The third reaction is $X_3+X_4\longrightarrow X_2+X_3+X_4$. The matrices are
\[
 \Y=\begin{pmatrix}1&1&0&0&0\\1&1&0&1&0\\1&1&1&0&0\\1&0&1&0&0\end{pmatrix},\qquad
 Q=\begin{pmatrix}-2&-1&-2&-1\\-2&-2&-1&0\\-1&-1&-1&-1\\-1&0&-1&-1\end{pmatrix}.
\]
Here $d_Q=1$ and $(c_1,c_2,c_3,c_4)=(-1,0,0,1)$. Since $c_1c_4<0$, Theorem~\ref{thm:mixed} gives a transverse Hopf point.

\emph{(ii) Class $1$.} Changing $\alpha_{43}$ from $1$ to $0$ replaces the third reaction by $X_3\longrightarrow X_2+X_3$. Its rate changes from $\kappa_3x_3x_4$ to $\kappa_3x_3$, while $\N_0$ stays fixed. Since the third column of $\N_0$ is $(0,1,0,0)^\top$, only $q_{24}$ changes, from $0$ to $-1$. Now $d_Q=1$ and $(c_1,c_2,c_3,c_4)=(0,0,1,1)$, so Theorem~\ref{thm:mixed} no longer applies. However, $\delta_1=2$ and $(p_{12},p_{13},p_{14})=(2,0,1)$ give $\Theta_1=2(1-2)=-2$ and $p_{12}c_3=2$. Thus Theorem~\ref{thm:dominant} gives a transverse Hopf point for this completion as well.
\end{example}

The dominant scaling criterion gives a transverse Hopf point in $45{,}040$ further classes. For the remaining $9{,}170$, we apply the four estimates $\Phi_i\ge\Theta_i$ simultaneously to obtain a quadratic lower bound on $\Delta(h)/\Pi(h)$. Recall from \eqref{eq:d2} and Table~\ref{tab:coeff} that $T_{ijk}$ is the coefficient of $h_ih_jh_k$ in $\Delta_2$ and $L_{ij}$ that of $h_ih_j\Pi(h)$ in $\Delta$. In the sum over $i<j<k$ below, $l$ denotes the remaining index in $\{1,2,3,4\}$.

\begin{theorem}\label{thm:lower}
Assume $c_i\ge0$ for all $i$. Then for every $h>0$,
\begin{equation}\label{eq:lower}
 \frac{\Delta(h)}{\Pi(h)}\ge\sum_i\Theta_i h_i^2+\sum_{i<j}L_{ij}h_ih_j.
\end{equation}
In particular, let $W$ be the real symmetric matrix with entries
\begin{equation}\label{eq:W}
 W_{ii}=\Theta_i,\qquad W_{ij}=\tfrac12\min(L_{ij},0)\quad(i\ne j).
\end{equation}
If $W$ is positive semidefinite, the network admits no transverse Hopf point.
\end{theorem}
\begin{proof}
The exact decomposition of $\Delta(h)/\Pi(h)$ is
\begin{equation}\label{eq:decompose}
 \begin{aligned}
 \frac{\Delta(h)}{\Pi(h)}={}&\sum_i h_i^2\Phi_i(h_{\widehat i})
 +\sum_{i<j}L_{ij}h_ih_j\\
 &+\sum_{i<j<k}c_l T_{ijk}\frac{h_ih_jh_k}{h_l}.
 \end{aligned}
\end{equation}
In $h_i^2\Phi_i$, the products with $j\ne k$ in \eqref{eq:phi} give the terms proportional to $h_i^2 h_j/h_k$. Those with $j=k$, together with $-\delta_i^2d_Qh_i^2$, give $K_i h_i^2$. The two remaining sums in \eqref{eq:decompose} follow from Table~\ref{tab:coeff}. By Lemma~\ref{lem:structure}, the last sum is nonnegative. Equations \eqref{eq:inf} and \eqref{eq:decompose} imply \eqref{eq:lower}. If $W$ is positive semidefinite, then discarding the positive cross terms gives
\[
 \frac{\Delta(h)}{\Pi(h)}\ge h^\top Wh\ge0.
\]
A differentiable nonnegative function has zero gradient at every interior zero. Theorem~\ref{thm:regular} therefore excludes a transverse Hopf point.
\end{proof}

Expanding the square in \eqref{eq:theta} and using \eqref{eq:K} gives
\[
 \Theta_i=K_i+2\delta_i\sum_{\substack{j<k\\j,k\ne i}}\sqrt{p_{ij}c_jp_{ik}c_k}\ \ge K_i.
\]
The next example shows that $\Delta(h)$ can be strictly positive for all $h>0$ even when its coefficients have both signs.

\begin{example}\label{ex:compensate}
Consider the completion of canonical matrix $369$ listed first among the exclusions in the supplementary data. Its primitive positive kernel vector is $r=\one$ and its core matrix is
\[
 Q=\begin{pmatrix}-2&-1&-1&-1\\-1&-1&0&-1\\-1&0&-1&-1\\-1&0&1&-1\end{pmatrix},
\]
for which $(c_1,c_2,c_3,c_4)=(2,2,1,0)$, $d_Q=2$ and $(K_1,K_2,K_3,K_4)=(-2,1,2,4)$. The six $L_{ij}$ in lexicographic order are $(2,5,6,7,6,10)$. Although $K_1<0$, the square-root term gives $\Theta_1=2(\sqrt2+1)^2-8=4\sqrt2-2>0$. For $i>1$ we have $\Theta_i\ge K_i>0$. Since all $L_{ij}>0$, $W$ is diagonal and positive definite. The bound \eqref{eq:lower} in Theorem~\ref{thm:lower} therefore gives $\Delta(h)>0$ for all $h>0$, ruling out even a spectral Hopf point.
\end{example}

To compare the radicals in Theorems~\ref{thm:dominant} and~\ref{thm:lower}, we use the rational bounds
\[
  \frac{\lfloor\sqrt{10^6p_{ij}c_jp_{ik}c_k}\rfloor}{1000}
  \le\sqrt{p_{ij}c_jp_{ik}c_k}\le
  \frac{\lceil\sqrt{10^6p_{ij}c_jp_{ik}c_k}\rceil}{1000}.
\]
A negative upper bound proves $\Theta_i<0$ in \eqref{eq:dom}. In \eqref{eq:W} we replace the diagonal entries by their rational lower bounds and test all principal minors of the resulting matrix for nonnegativity. Restoring the exact diagonal adds a positive semidefinite matrix, so this test suffices for exclusion. We retain all classes for which neither bound is conclusive.

\subsection{Univariate sections and nonnegativity certificates}\label{sec:residual}

The quadratic lower bound excludes $8{,}544$ classes. For the remaining $626$, we first look for regular zeros on lines parallel to the coordinate axes.

Fix three coordinates of $h$ at positive rational values and denote the remaining coordinate by $\theta>0$. We call the resulting polynomial $G(\theta)=\Delta(h)$ a \emph{univariate section} of $\Delta$. By Section~\ref{sec:coeff}, the degree of $G$ is at most three.

\begin{lemma}\label{lem:univariate}
Let $G$ be a univariate section of $\Delta$. If $G$ takes both signs on $(0,\infty)$ and is not a cubic with a triple root, then $G$ has a simple positive root. Under \eqref{eq:first}, this gives a transverse Hopf point.
\end{lemma}
\begin{proof}
Since $G$ takes both signs, it has a positive root of odd multiplicity. The degree bound and the exclusion of a triple root imply that this root is simple. Hence the corresponding partial derivative of $\Delta$ is nonzero, and Theorem~\ref{thm:regular} applies.
\end{proof}

Write $G_i$ for the coefficient of $\theta^i$ in $G$. If $G_3\ne0$, a triple root occurs precisely when $G_2^2=3G_3G_1$ and $G_2^3=27G_3^2G_0$. We establish opposite signs either by evaluating $G$ at positive rational points or by comparing its lowest and highest nonzero coefficients, which determine its signs near $0$ and $+\infty$. This proves existence in $144$ of the $626$ classes.

\Needspace*{8\baselineskip}
For a class left undecided by Section~\ref{sec:exist}, we show how to choose a univariate section of $\Delta$ that has a simple positive root.

\begin{example}\label{ex:univariate}
For class $267$ the core matrix is
\[
 Q=\begin{pmatrix}-2&0&-2&-1\\-1&-1&-1&0\\-1&0&-1&-1\\-1&1&0&-1\end{pmatrix},
\]
with $d_Q=1$ and $(c_1,c_2,c_3,c_4)=(0,1,0,0)$. Since all $c_i\ge0$, Theorem~\ref{thm:mixed} does not apply. Equation~\eqref{eq:theta} gives $(\Theta_1,\Theta_2,\Theta_3,\Theta_4)=(0,-1,0,0)$. Only $i=2$ satisfies $\Theta_i<0$, but then $c_k=0$ for every $k\ne i$, so the second condition in \eqref{eq:dom} fails. Also, $W_{22}=-1$ prevents $W$ from being positive semidefinite, so Theorem~\ref{thm:lower} cannot exclude this class.

Setting $h_2=h_3=h_4=1$ gives $\Delta(\theta,1,1,1)=2\theta^2(\theta+1)>0$ for all $\theta>0$. By \eqref{eq:coeffs} and \eqref{eq:hurwitz}, the constant term of $\Delta(\theta,h_2,1,1)$ is zero and its linear coefficient is $(h_2+2)(1-h_2^2)$. For $h_2>1$ the section is therefore negative for small $\theta>0$. Taking $h_2=2$ gives
\[
 G(\theta)=\Delta(\theta,2,1,1)=\theta(2\theta^2-3\theta-12).
\]
At the positive root $\theta_0=(3+\sqrt{105})/4$, we have $G'(\theta_0)=\theta_0\sqrt{105}>0$. Hence Lemma~\ref{lem:univariate} gives a transverse Hopf point.
\end{example}

The chosen univariate sections leave $482$ classes undecided. To prove that $\Delta$ is nonnegative on the entire positive orthant for these classes, we group together those whose characteristic polynomials agree after rescaling and permuting the variables.

We first absorb the diagonal magnitudes of $Q$ into the coordinates. Recall that $\delta_i=-q_{ii}>0$. With $\delta=(\delta_1,\ldots,\delta_4)^\top$, set $\widetilde{Q}=\diag(\delta)^{-1}Q$ and $w=\diag(\delta)h$. By \eqref{eq:bounds}, the diagonal entries of $\widetilde{Q}$ are $-1$ and all entries have absolute value at most one. Since $\diag(\delta)^{-1}Q\diag(h)\diag(\delta)=\widetilde{Q}\diag(w)$, we obtain the normalized coefficients
\begin{equation}\label{eq:normalized}
 \widetilde{p}_{ij}=\frac{p_{ij}}{\delta_i\delta_j},\qquad
 \widetilde{c}_i=\frac{c_i}{\prod_{j\ne i}\delta_j},\qquad
 \widetilde{d}_Q=\frac{d_Q}{\prod_j\delta_j}.
\end{equation}
Collect the normalized second- and third-order minors, with the signs in \eqref{eq:minors}, in the tuples
\[
 \widetilde{p}=(\widetilde{p}_{12},\widetilde{p}_{13},\widetilde{p}_{14},\widetilde{p}_{23},\widetilde{p}_{24},\widetilde{p}_{34}),\qquad
 \widetilde{c}=(\widetilde{c}_1,\widetilde{c}_2,\widetilde{c}_3,\widetilde{c}_4).
\]
The \emph{normalized signature} of $\widetilde{Q}$ is $(\widetilde{p},\widetilde{c},\widetilde{d}_Q)$. Two classes have the same \emph{type} if their normalized signatures agree after a single permutation of the four species, applied simultaneously to both indices of $\widetilde{p}_{ij}$ and the index of $\widetilde{c}_i$. The lexicographically least of the $24$ normalized signatures obtained in this way represents the type. This gives $27$ types, numbered in Table~\ref{tab:types} of Appendix~\ref{app:signatures}.

The normalized third Hurwitz determinant $\widetilde{\Delta}(w)$ is given by \eqref{eq:coeffs} and \eqref{eq:hurwitz} with $\delta_i=1$ and $(p_{ij},c_i,d_Q,h)$ replaced by $(\widetilde{p}_{ij},\widetilde{c}_i,\widetilde{d}_Q,w)$. Since $\widetilde{\Delta}(w)=\Delta(h)$ and $w=\diag(\delta)h$ is invertible, one test for regular positive zeros suffices for each type.

For $24$ of the $27$ types, accounting for $434$ classes, the weighted arithmetic--geometric mean (AM--GM) inequality gives $\widetilde{\Delta}(w)\ge0$ on $\pos^4$ (Appendix~\ref{app:amgm}). For the remaining $48$ classes of types $15$, $16$ and~$18$, Propositions~\ref{prop:family} and~\ref{prop:interval} establish strict positivity. In each of the $482$ classes, $\Delta$ therefore attains a minimum at every positive zero, so its gradient vanishes there. By Theorem~\ref{thm:regular}, none of these classes admits a transverse Hopf point.

\subsection{The classification theorem and an explicit crossing}\label{sec:count}
We apply the criteria in the order listed in Table~\ref{tab:final},
starting with the $82{,}578$ candidate classes. At each step, we
consider only those classes for which the preceding criteria have
neither established nor ruled out the existence of a transverse Hopf
point. Thus, even if several criteria apply to the same class, each
class is counted exactly once, under the first criterion that
determines whether it admits a transverse Hopf point.
Appendix~\ref{app:exceptional} gives the proofs for the last four criteria,
and Table~\ref{tab:types} lists the types covered by each.
Recall that $W$ is the symmetric matrix defined in \eqref{eq:W}.
Parts~(i) and~(ii) of Example~\ref{ex:mixed} illustrate the first two existence criteria in Table~\ref{tab:final}. Example~\ref{ex:univariate} illustrates the third.

\begin{table}[htbp]
\centering\small
\caption{Transverse Hopf points among the $82{,}578$ candidate classes.}\label{tab:final}
\begin{tabular*}{\linewidth}{@{\extracolsep{\fill}}llrr@{}}
\toprule
Criterion & Reference & Existence & Exclusion\\\midrule
Third-order principal minors of both signs & Theorem~\ref{thm:mixed} & 28,368 & --\\
Dominant scaling ($h_i\to\infty$) & Theorem~\ref{thm:dominant} & 45,040 & --\\
Quadratic lower bound ($W$ positive semidefinite) & Theorem~\ref{thm:lower} & -- & 8,544\\
Simple positive root of a univariate section of $\Delta$ & Lemma~\ref{lem:univariate} & 144 & --\\\midrule
Two-term AM--GM with equal weights (21 types) & Lemma~\ref{lem:amgm} & -- & 390\\
AM--GM with unequal weights (types 22, 25, 27) & Lemma~\ref{lem:amgm} & -- & 44\\
Completion of the square (types 15 and 16) & Proposition~\ref{prop:family} & -- & 32\\
Four intervals for $w_4/w_3$ (type 18) & Proposition~\ref{prop:interval} & -- & 16\\\midrule
\multicolumn{2}{@{}l}{Total} & 73,552 & 9,026\\\bottomrule
\end{tabular*}
\end{table}

\begin{theorem}\label{thm:main}
Exactly $73{,}552$ natural equivalence classes of compatible pairs admit a transverse Hopf point. They occur on $9{,}205$ of the $22{,}155$ canonical stoichiometric matrices. In each class a single rate constant can serve as the crossing parameter, and the other two eigenvalues have negative real parts.
\end{theorem}
\begin{proof}
Of the classes enumerated in Section~\ref{sec:enum}, Corollary~\ref{cor:first} and Theorem~\ref{thm:coeff} exclude $3{,}131{,}235$. The existence column of Table~\ref{tab:final} gives $28{,}368+45{,}040+144=73{,}552$ classes with a regular positive zero on $9{,}205$ distinct canonical matrices. The exclusion column accounts for all other candidate classes. The last assertion follows from Theorem~\ref{thm:regular}.
\end{proof}

For a third completion of $\N_0$ from Example~\ref{ex:matrix}, we locate a transverse Hopf point and show how to induce a crossing there by varying a single rate constant. Examples~\ref{ex:nonzero} and~\ref{ex:bothcriticalities} use this point to study criticality.

\begin{example}\label{ex:crossing}
For class $3$, take $\N=\N_0$, $r=\one$ and
\[
 \Y=\begin{pmatrix}1&1&1&0&0\\1&1&0&1&0\\1&0&0&0&0\\1&1&0&0&0\end{pmatrix},
 \qquad
 Q=\N_0\Y^\top=
 \begin{pmatrix}-2&-1&-1&-2\\-1&-2&-1&-2\\-1&-1&-1&-1\\-1&0&-1&-1\end{pmatrix}.
\]
Writing $0$ for the empty complex, we obtain the five reactions in column order,
\[
 \begin{aligned}
 X_1+X_2+X_3+X_4&\longrightarrow 0, & X_1+X_2+X_4&\longrightarrow X_4,\\
 X_1&\longrightarrow X_1+X_2, & X_2&\longrightarrow X_1+X_2+X_4,\\
 0&\longrightarrow X_1+X_2+X_3.
 \end{aligned}
\]
Equations \eqref{eq:minors} and \eqref{eq:theta} give $d_Q=1$, $(c_1,c_2,c_3,c_4)=(1,0,1,1)$, $\Theta_1=-2$ and $p_{12}c_3=3$. Thus this class is counted under dominant scaling in Table~\ref{tab:final}. To obtain an explicit point, we set $h=(1,\theta,1,1)^\top$. Equations \eqref{eq:coeffs} and \eqref{eq:hurwitz} give
\[
 (b_1,b_2,b_3,b_4)=(4+2\theta,1+6\theta,3\theta,\theta),\qquad
 G(\theta)=\Delta(h)=\theta(32\theta^2+53\theta-4).
\]
The positive root of $G$ and the corresponding reciprocal steady-state concentrations are
\begin{equation}\label{eq:class3root}
 \theta_*=\frac{\sqrt{3321}-53}{64},\qquad h^*=(1,\theta_*,1,1)^\top.
\end{equation}
Since $G'(\theta_*)=\theta_*(64\theta_*+53)>0$, we have $h^*\in\mathcal H$, the set of regular positive zeros in \eqref{eq:hopfset}. Taking $\lambda=1$ in \eqref{eq:recover} gives
\[
 \xv^*=(1,\theta_*^{-1},1,1)^\top,\qquad
 \kappa^*=(\theta_*,\theta_*,1,\theta_*,1)^\top.
\]
Varying $\theta$ with $h_1=h_3=h_4=1$ and $\lambda=1$ changes $\kappa_1$, $\kappa_2$ and $\kappa_4$ simultaneously. To vary $\kappa_1$ alone, keep $\kappa_2,\ldots,\kappa_5$ at their displayed values. The fifth reaction fixes $\lambda=1$, the third and fourth fix $h_1=1$ and $h_2=\theta_*$, and the second then fixes $h_4=1$. Thus the first reaction gives $h_3=\kappa_1/\theta_*$. Along this branch \eqref{eq:coeffs} gives
\[
 \begin{aligned}
 b_1&=3+2\theta_*+h_3,& b_2&=5\theta_*+(1+\theta_*)h_3,\\
 b_3&=\theta_*(1+2h_3),& b_4&=\theta_*h_3.
 \end{aligned}
\]
Substitution into \eqref{eq:hurwitz} and differentiation with respect to $\kappa_1$ give
\[
 \left.\frac{\diff}{\diff\kappa_1}\Delta(1,\theta_*,\kappa_1/\theta_*,1)
 \right|_{\kappa_1=\theta_*}
 =26\theta_*^2+56\theta_*-1>0,
\]
where $\theta_*>1/16$. Thus $\kappa_1$ alone produces a transverse crossing.
\end{example}

\section{Networks admitting a nondegenerate Hopf bifurcation}\label{sec:lyap}

By Theorem~\ref{thm:main}, exactly $73{,}552$ natural equivalence
classes of minimal zero-one networks admit a transverse Hopf point.
To complete the classification, it remains to determine which of
these classes admit a nondegenerate Hopf bifurcation.
Recall from Section~\ref{sec:lyapformula} that a Hopf bifurcation
at a transverse Hopf point is nondegenerate if and only if the
first Lyapunov coefficient $l_1$ is nonzero.
The criteria established in Section~\ref{sec:spectral} concern the
eigenvalues of the Jacobian matrix and their variation with the
rate constants. The first Lyapunov coefficient also depends on
the second and third derivatives of the vector field at the
steady state. Thus, for each of the $73{,}552$ classes, we need
to determine whether there exists a transverse Hopf point at
which $l_1\ne 0$.

Recall from \eqref{eq:hopfset} that $\mathcal Z$ denotes the
positive zero set of the third Hurwitz determinant $\Delta$ and
that $\mathcal H\subseteq\mathcal Z$ consists of its regular zeros.
In Section~\ref{sec:l1formula}, we rescale the mass-action system
and derive a formula for the first Lyapunov coefficient on
$\mathcal Z$.
In Section~\ref{sec:l1witness}, we use interval arithmetic to
verify that, for each class in Theorem~\ref{thm:main}, there
exists a point in $\mathcal H$ at which $l_1\ne 0$.
We thereby establish that a minimal zero-one network admits a
nondegenerate Hopf bifurcation if and only if it admits a
transverse Hopf point (Theorem~\ref{thm:nondegenerate}).

\subsection{The first Lyapunov coefficient of the rescaled system}\label{sec:l1formula}

Recall from Section~\ref{sec:coeff} that $h_i=1/x_i^*$ and that the steady-state flux is $\lambda r$, where $r$ is the primitive positive kernel vector of $\N$. Following the rescaling in~\cite{BB}, we move the steady state to $\one$ and remove the common flux scale by setting $\yv=(y_1,\ldots,y_4)^\top$ with $y_i=h_ix_i$ and $t_{\mathrm{sc}}=\lambda t$. Let $\varphi=(\varphi_1,\ldots,\varphi_5)^\top$ denote the vector of reaction monomials. Equation~\eqref{eq:recover} gives
\begin{equation}\label{eq:scaledfield}
 \frac{\diff\yv}{\diff t_{\mathrm{sc}}}=\diag(h)\N \diag(r)\varphi(\yv),\qquad
 \varphi_j(\yv)=\prod_{i=1}^4 y_i^{\alpha_{ij}}.
\end{equation}
With $Q$ as in \eqref{eq:Q}, the Jacobian at $\yv=\one$ is $A(h)=\diag(h)Q$, similar to $J_*(h,1)=Q\diag(h)$. The changes of concentration and time used in \eqref{eq:scaledfield} preserve the sign of $l_1$.

Let $B$ and $C$ denote the second and third derivatives of the vector field in \eqref{eq:scaledfield} at $\yv=\one$, viewed as symmetric multilinear maps. For fixed $h$, we write $A$ for $A(h)$ and suppress the dependence of $B,C$ on $h$. With $\xi=\yv-\one$, the Taylor expansion through degree three is
\begin{equation}\label{eq:taylor}
 \frac{\diff\xi}{\diff t_{\mathrm{sc}}}=A\xi+\tfrac12 B(\xi,\xi)+\tfrac16 C(\xi,\xi,\xi)+O(\|\xi\|^4).
\end{equation}
Every reaction monomial in \eqref{eq:scaledfield} is multi-affine, meaning that its degree in each variable is at most one. Repeated differentiation in the same variable thus gives zero. Factor out the dependence on $h$ by writing $B=\diag(h)B_0$ and $C=\diag(h)C_0$. For complex directions $\xi^{(1)},\xi^{(2)},\xi^{(3)}\in\mathbb C^4$, the maps $B_0,C_0$ have components
\begin{align}
 (B_0(\xi^{(1)},\xi^{(2)}))_i&=\sum_{a=1}^5 n_{ia}r_a
       \sum_{j\ne k}\alpha_{ja}\alpha_{ka}\xi^{(1)}_j\xi^{(2)}_k,\label{eq:B0}\\
 (C_0(\xi^{(1)},\xi^{(2)},\xi^{(3)}))_i&=\sum_{a=1}^5 n_{ia}r_a
       \sum_{j\ne k}\ \sum_{l\notin\{j,k\}}
         \alpha_{ja}\alpha_{ka}\alpha_{la}\xi^{(1)}_j\xi^{(2)}_k\xi^{(3)}_l.\label{eq:C0}
\end{align}
Recall that $n_{ia}$ and $\alpha_{ia}$ are entries of $\N$ and $\Y$, respectively. The inner sums run over ordered pairs and triples of distinct indices in $\{1,2,3,4\}$. A reaction involving four distinct reactant species contributes to both sums, since the derivatives are evaluated at $\yv=\one$.

For $h\in\mathcal Z$, let $l_1(h)$ denote the first Lyapunov coefficient of \eqref{eq:scaledfield} at $\yv=\one$. By \eqref{eq:factor}, the frequency is $\omega(h)=\sqrt{b_3(h)/b_1(h)}$, abbreviated to $\omega$. Choose a complex right eigenvector $q$ and a left eigenvector written as a row $\ell$ such that
\[
 Aq=\iu\omega q,\qquad \ell A=\iu\omega\ell,\qquad
 \ell q=1,\qquad \|q\|=1.
\]
For complex scalars and vectors, an overbar denotes complex conjugation, applied entrywise to vectors. The row $\ell$ is the conjugate transpose of the adjoint eigenvector. With this convention, the standard formula for the first Lyapunov coefficient~\cite{Kuz} becomes
\begin{equation}\label{eq:l1}
\begin{split}
 l_1(h)=\frac{1}{2\omega}\Rea\,\ell\big[&C(q,q,\bar q)
 -2B(q,A^{-1}B(q,\bar q))\\
 &+B(\bar q,(2\iu\omega I-A)^{-1}B(q,q))\big].
\end{split}
\end{equation}
The inverses exist because neither $0$ nor $2\iu\omega$ is an eigenvalue of $A$ by Theorem~\ref{thm:regular}. Multiplying $h$ by a positive scalar multiplies $A,B,C$ and $\omega$ by that scalar and leaves $q,\ell$ unchanged. Each inverse in \eqref{eq:l1} scales by the reciprocal factor, so the bracket and $2\omega$ scale alike. Thus $l_1$ is constant on each ray in $\mathcal Z$.

Two classes of the same type (Section~\ref{sec:residual}) can have different reaction monomials and therefore require separate checks of \eqref{eq:l1}.

\subsection{Verification of nondegeneracy by interval arithmetic}\label{sec:l1witness}

The existence criteria in Section~\ref{sec:exist} need not locate a transverse Hopf point explicitly. To evaluate $l_1$ at such a point in each class, we use a univariate section $G$ of $\Delta$. Recall from Section~\ref{sec:residual} that $G$ is obtained by fixing three coordinates of $h$ at positive rational values. Suppose that on a closed interval in $(0,\infty)$ with rational endpoints, the product of the endpoint values of $G$ is nonpositive and $G'$ never vanishes. Then the interval contains exactly one root of $G$, and this root is simple. Since $G'$ has degree at most two, we need only check that its values at the endpoints and any interior extremum are all strictly positive or all strictly negative.

We evaluate $l_1$ at $h/h_4$. Since $\Delta$ is homogeneous of degree six, $\nabla_h\Delta$ is homogeneous of degree five. Thus this rescaling preserves regularity as well as the value of $l_1$.

At the rescaled point, recall that $A=A(h)$ and $\omega=\omega(h)$. To evaluate \eqref{eq:l1}, we use the adjugate $\operatorname{adj}(\iu\omega I-A)$. Since $\iu\omega$ is simple, this matrix has rank one and trace $\psi_A'(\iu\omega)\ne0$.

Let $q_0$ and $\ell_0$ be any nonzero right and left eigenvectors of $A$ for $\iu\omega$, respectively, before normalization. For instance, we may take any nonzero column and any nonzero row of $\operatorname{adj}(\iu\omega I-A)$. The adjugate is a nonzero multiple of $q_0\ell_0$, so its nonzero trace implies $\ell_0 q_0\ne0$. Write $\mathcal G(q)$ for the bracket in \eqref{eq:l1}, allowing arbitrary $q\in\mathbb C^4$. For $q=q_0/\|q_0\|$, multilinearity and the condition $\ell q=1$ give
\[
 \mathcal G(q)=\frac{\mathcal G(q_0)}{\|q_0\|^3},\qquad
 \ell=\frac{\|q_0\|}{\ell_0 q_0}\,\ell_0.
\]
Substitution in \eqref{eq:l1} yields
\begin{equation}\label{eq:l1adj}
 l_1(h)=\frac{\Rea\{\ell_0\,\mathcal G(q_0)/(\ell_0 q_0)\}}{2\omega\,\|q_0\|^2}.
\end{equation}
We enclose the root, $\omega$ and the quantities in \eqref{eq:l1adj} by interval arithmetic with outward rounding~\cite{Moore}. Each lower endpoint is rounded down and each upper endpoint up. We bound real and imaginary parts separately. A sign is established once all divisor enclosures exclude zero and the interval for $l_1$ lies wholly on one side of zero.

For class $3$, an exact evaluation of \eqref{eq:l1adj} provides an independent check on the sign obtained by interval arithmetic at the point in Example~\ref{ex:crossing}. Recall from \eqref{eq:class3root} that $h^*=(1,\theta_*,1,1)^\top$, where $\theta_*$ is the positive root of $32\theta^2+53\theta-4$.

\begin{example}\label{ex:nonzero}
The reaction monomials in \eqref{eq:scaledfield} are
\[
 \varphi(\yv)=(y_1y_2y_3y_4,\ y_1y_2y_4,\ y_1,\ y_2,\ 1)^\top .
\]
Only the first two contribute to $B$ and $C$. At $h^*$ the frequency satisfies
\[
 \omega^2=\frac{3\theta_*}{4+2\theta_*}=\frac{16\theta_*-1}{3}.
\]
In \eqref{eq:l1adj}, take the first column and first row of $\operatorname{adj}(\iu\omega I-A(h^*))$ for $q_0$ and $\ell_0$, respectively. The relations $32\theta_*^2=4-53\theta_*$ and $(\iu\omega)^2=-\omega^2$ reduce each complex entry to a linear combination of $1$ and $\iu\omega$ over $\mathbb Q(\theta_*)$. Its real part is the coefficient of $1$. Using $B=\diag(h^*)B_0$ and $C=\diag(h^*)C_0$ with $B_0,C_0$ from \eqref{eq:B0} and \eqref{eq:C0} gives
\[
 \|q_0\|^2=\frac{1628-22499\theta_*}{128},\qquad
 2\omega l_1(h^*)=\frac{7545497-109534208\theta_*}{50048190}.
\]
The polynomial $32\theta^2+53\theta-4$ is increasing for $\theta>0$ and is negative at $7/100$. Hence $\theta_*>7/100$, which makes the last numerator negative. This sign agrees with the interval enclosure in the first row of Table~\ref{tab:bothwitness}. Together with the crossing in Example~\ref{ex:crossing}, it shows that varying $\kappa_1$ alone induces a nondegenerate supercritical Hopf bifurcation at $h^*$.
\end{example}

\begin{theorem}\label{thm:nondegenerate}
A minimal zero-one network admits a nondegenerate Hopf bifurcation at a positive steady state if and only if it admits a transverse Hopf point. Among the $3{,}213{,}813$ natural equivalence classes of minimal zero-one networks admitting a positive steady state, exactly $73{,}552$ satisfy these equivalent conditions. In each such class one can induce a nondegenerate Hopf bifurcation by varying a single rate constant with the others fixed. The two eigenvalues outside the critical pair have negative real parts.
\end{theorem}
\begin{proof}
Necessity follows from the definition of nondegeneracy in Section~\ref{sec:lyapformula}. For each class in Theorem~\ref{thm:main}, the supplementary data specify a univariate section $G$ of $\Delta$ and a rational interval isolating a simple positive root of $G$. The enclosure of $l_1$ at the corresponding point excludes zero. Simplicity of the root gives a nonzero partial derivative of $\Delta$ there. By Theorem~\ref{thm:regular}, varying a single rate constant yields a transverse crossing, with the remaining eigenvalues in the open left half-plane. Since $l_1\ne0$, the bifurcation is nondegenerate. Lemma~\ref{lem:transfer} transfers the conclusion to every representative of the class.
\end{proof}

\section{Attainable Hopf criticalities}\label{sec:criticality}

By Theorem~\ref{thm:nondegenerate}, exactly $73{,}552$ natural
equivalence classes of minimal zero-one networks admit a
nondegenerate Hopf bifurcation. Recall from
Section~\ref{sec:lyapformula} that a Hopf bifurcation at a
transverse Hopf point is supercritical if $l_1<0$ and subcritical
if $l_1>0$. In Section~\ref{sec:l1witness}, we determined the sign
of the first Lyapunov coefficient $l_1$ at one transverse Hopf
point for each of these classes. This establishes the existence
of at least one of the two criticalities in each class.
It remains to determine whether the same network can also admit
a Hopf bifurcation of the opposite criticality for a different
choice of rate constants.

Recall from \eqref{eq:hopfset} that $\mathcal Z$ parametrizes
the spectral Hopf points and $\mathcal H\subseteq\mathcal Z$
parametrizes the transverse Hopf points, up to a positive
rescaling of time. To establish the existence of both
criticalities, it suffices to find two points in $\mathcal H$
at which $l_1$ has opposite signs. To exclude one of the two
criticalities, however, we need to show that $l_1$ is either
nonnegative or nonpositive throughout $\mathcal H$.
Therefore, we are interested in determining the signs attained
by $l_1$ on the entire set $\mathcal H$. By
Lemma~\ref{lem:transfer}, it suffices to consider one
representative of each natural equivalence class.

In Section~\ref{sec:signpoly}, we reduce the determination of
the signs attained by $l_1$ to a constrained polynomial sign
problem. In Section~\ref{sec:newton}, we use univariate sections,
quadratic sections and constrained Newton expansions to establish
the existence of both criticalities.
In Section~\ref{sec:bernstein}, we derive sufficient conditions
for $l_1$ to be strictly positive or strictly negative throughout
$\mathcal Z$, thereby excluding one of the two criticalities.
Finally, in Section~\ref{sec:partial}, we present a partial
classification of the $73{,}552$ classes according to their
attainable criticalities (Theorem~\ref{thm:criticality}) and
discuss the remaining unresolved cases.

\subsection{Reduction to a constrained polynomial sign problem}\label{sec:signpoly}

Recall from Section~\ref{sec:l1formula} that $A(h)=\diag(h)Q$ and that $\omega=\omega(h)=\sqrt{b_3/b_1}$ for $h\in\mathcal Z$. Since $A(h)$ is linear in $h$ and $l_1$ is constant on rays, $h/\omega$ has frequency one and $l_1(h/\omega)=l_1(h)$. The normalized concentrations $\mu=(\mu_1,\ldots,\mu_4)^\top$ and the corresponding Jacobian are
\begin{equation}\label{eq:tparam}
 \mu_i=\omega/h_i=\omega x_i^*,\qquad i=1,\ldots,4,\qquad A(\mu^{-1})=\diag(\mu)^{-1}Q=A(h)/\omega.
\end{equation}
The resulting matrix $A(\mu^{-1})$ has critical eigenvalues $\pm\iu$. For arbitrary $\mu\in\pos^4$, set $p_\mu(\zeta)=\Pi(\mu)\psi_{A(\mu^{-1})}(\zeta)$, where $\Pi(\mu)=\prod_i\mu_i$. Write $d_k$ for the coefficient of $\zeta^k$ in $p_\mu$ for $1\le k\le4$. Then
\begin{equation}\label{eq:polyp}
 p_\mu(\zeta)=\det(\zeta \diag(\mu)-Q)=d_4\zeta^4+d_3\zeta^3+d_2\zeta^2+d_1\zeta+d_Q.
\end{equation}
By the similarity of $A(\mu^{-1})$ and $J_*(\mu^{-1},1)$, $d_{4-k}=\Pi(\mu)b_k(\mu^{-1})$ for $1\le k\le3$. Substituting \eqref{eq:coeffs} gives
\begin{align*}
 d_4&=\Pi(\mu), & d_3&=\sum_i\delta_i\prod_{j\ne i}\mu_j,\\
 d_2&=\sum_{i<j}p_{ij}\prod_{k\notin\{i,j\}}\mu_k,& d_1&=\sum_i c_i\mu_i.
\end{align*}
The real and imaginary parts of $p_\mu(\iu)$ are, respectively,
\begin{equation}\label{eq:fg}
 f(\mu)=d_4-d_2+d_Q,\qquad g(\mu)=d_1-d_3.
\end{equation}
Define the unit-frequency parameter set $\mathcal Z_1=\{\mu\in\pos^4:f(\mu)=g(\mu)=0\}$. Each $h\in\mathcal Z$ gives a $\mu\in\mathcal Z_1$ by \eqref{eq:tparam}. Conversely, on $\mathcal Z_1$ we have
\[
 p_\mu(\zeta)=(\zeta^2+1)(d_4\zeta^2+d_3\zeta+d_Q).
\]
Since $d_4,d_3,d_Q>0$, the other two roots have negative real parts and $\iu$ is simple. Thus the componentwise reciprocal $\mu^{-1}$ belongs to $\mathcal Z$ and has frequency one. In \eqref{eq:tparam}, $\mu^{-1}=h/\omega$, so all positive multiples of $h$ give the same $\mu$.

We next construct a polynomial whose sign determines that of $l_1$. Let $j\in\{1,2,3,4\}$ be the index of the coordinate $\mu_j$ to be eliminated. Set
\[
 K_\mu=\iu\diag(\mu)-Q=\diag(\mu)(\iu I-A(\mu^{-1})).
\]
Let $q^{(j)}$ and $\ell^{(j)}$ denote column $j$ and row $j$ of $\operatorname{adj}(K_\mu)$, respectively. Their common diagonal entry $q_j^{(j)}$, the $j$th component of $q^{(j)}$, is nonzero by Lemma~\ref{lem:adjnonzero} in Appendix~\ref{app:polynomial}. For $\mu\in\mathcal Z_1$, we have $K_\mu q^{(j)}=0$ and $\ell^{(j)}K_\mu=0$. Recall that $q_0$ and $\ell_0$ in Section~\ref{sec:l1witness} are unnormalized right and left eigenvectors of $A(h)$. At $h=\mu^{-1}$, the factorization of $K_\mu$ allows us to take
\[
 q_0=q^{(j)},\qquad \ell_0=\ell^{(j)}\diag(\mu).
\]

We choose column $j$ and row $j$ to keep both vectors independent of $\mu_j$. Indeed, $\mu_j$ occurs only in the $(j,j)$ entry of $K_\mu$. The cofactors forming $q^{(j)}$ omit row $j$ of $K_\mu$, while those forming $\ell^{(j)}$ omit column $j$. This choice bounds the degree in $\mu_j$ of the polynomial constructed below.

To construct the polynomial, define
\[
 D_1=-2d_3+2\iu(d_Q-d_4),\qquad
 D_2=12d_4-3d_Q-6\iu d_3.
\]
On $\mathcal Z_1$, the factorization of $p_\mu$ above gives $D_1=p_\mu'(\iu)$ and $D_2=p_\mu(2\iu)$. Set $E_0=\operatorname{adj}(-Q)$ and $E_2=\operatorname{adj}(2\iu\diag(\mu)-Q)$. Recall that $B=\diag(h)B_0$ and $C=\diag(h)C_0$ in Section~\ref{sec:l1formula}. For the chosen $j$, define
\begin{align*}
 M_0&=C_0(q^{(j)},q^{(j)},\overline{q^{(j)}}),\\
 M_1&=B_0(q^{(j)},E_0B_0(q^{(j)},\overline{q^{(j)}})),\\
 M_2&=B_0(\overline{q^{(j)}},E_2B_0(q^{(j)},q^{(j)})),\\
 L&=\ell^{(j)}(d_Q D_2M_0+2D_2M_1+d_Q M_2),\qquad H=D_1D_2q_j^{(j)}.
\end{align*}
Here $M_0,M_1,M_2,L,H$ depend on $j$ and $\mu$. The scalars $L,H$ are polynomials over $\mathbb Z[\iu]$. For real $\mu$, define the polynomial with integer coefficients
\begin{equation}\label{eq:signS}
 S_j(\mu)=\Rea(L\overline H).
\end{equation}
Let $\operatorname{sgn}$ denote the sign function. Appendix~\ref{app:polynomial} proves the identity
\begin{equation}\label{eq:signidentity}
 \operatorname{sgn}l_1(\mu^{-1})=\operatorname{sgn}S_j(\mu)\quad (\mu\in\mathcal Z_1).
\end{equation}
Since $D_1,D_2,E_2$ are at most linear in $\mu_j$, our choice of column and row gives $\deg_{\mu_j}L\le1$ and $\deg_{\mu_j}H\le2$. Thus $S_j$ has degree at most three in the coordinate to be eliminated.

As in Section~\ref{sec:lyapformula}, let $\nu_+$ denote the local eigenvalue branch with positive imaginary part in the critical pair, now parametrized by $\mu$. At a point of $\mathcal Z_1$, $\nu_+(\mu)=\iu$ for $A(\mu^{-1})$. Differentiating $p_\mu(\nu_+(\mu))=0$ there gives
\[
 \Der_\mu\nu_+=-\frac{\Der_\mu f+\iu \Der_\mu g}{p_\mu'(\iu)}.
\]
Since $A(\mu^{-1})$ is homogeneous of degree $-1$ in $\mu$, the derivative of $\nu_+$ in the radial direction $\mu$ is $-\iu$. Thus a transverse direction exists precisely when the image of $\Der_\mu\nu_+$, viewed as a real linear map, has dimension two. Multiplication by $-1/p_\mu'(\iu)$ is invertible, so this is equivalent to $\rank\Der_\mu(f,g)=2$.

The map $\mu\mapsto\mu^{-1}$ is a diffeomorphism of $\pos^4$, and $A(\mu^{-1})$ is similar to $J_*(\mu^{-1},1)$. By Lemma~\ref{lem:coord} and Theorem~\ref{thm:regular}, the rank condition is therefore equivalent to $\mu^{-1}\in\mathcal H$.

We now eliminate $\mu_j$. Recall from Section~\ref{sec:reduction} that $\mu_{\widehat j}$ omits entry $j$ and retains the original order. We use $x,y,z$ for these entries in any specified order. Let $f_0,f_1$ and $g_0,g_1$ be the constant and linear coefficients of $f$ and $g$ in $\mu_j$. By multi-affinity,
\[
 f=f_0+\mu_jf_1,\qquad g=g_0+\mu_jg_1.
\]
Expanding $p_\mu(\iu)=\det K_\mu$ along row $j$ gives $f_1+\iu g_1=\iu q_j^{(j)}$, which is nonzero for positive remaining coordinates by Lemma~\ref{lem:adjnonzero}. Thus at least one equation determines $\mu_j$. Denote the consistency determinant by $R_0$. Write $n_*,d_*$ for the numerator and positive denominator in the chosen recovery formula $\mu_j=n_*/d_*$. In general,
\begin{equation}\label{eq:resultantR}
 R_0=f_0g_1-f_1g_0,\qquad n_*=-f_0f_1-g_0g_1,\qquad d_*=f_1^2+g_1^2>0.
\end{equation}
The equations are consistent precisely when $R_0=0$. Then $f_1f+g_1g=0$ gives the recovery formula in \eqref{eq:resultantR}. If $g_1<0$ throughout the positive orthant, solving $g=0$ gives the simpler pair $(n_*,d_*)=(g_0,-g_1)$. The two ratios agree on $R_0=0$. With either choice, $f=g=0$ and $\mu_j>0$ are equivalent to
\[
 R_0=0,\qquad n_*>0,\qquad \mu_j=n_*/d_*.
\]
The simpler formula applies whenever $c_j\le0$, since $g_1$ is $c_j$ minus a sum of positive terms. Each product in $R_0$ has two multi-affine factors, so $\deg_z R_0\le2$. Choose $R=R_0$ or $R=-R_0$. For fixed $x,y$ write $R(z)$ for $R(x,y,z)$ and denote its coefficients by $a,b,c$, so that
\begin{equation}\label{eq:quadraticR}
 R(z)=a(x,y)z^2+b(x,y)z+c(x,y).
\end{equation}
When $a\ne0$ and both roots are real, we denote them by $z_-\le z_+$, counting multiplicity. A root $z$ of $R$ is \emph{admissible} if $x,y,z>0$ and $n_*>0$. The last inequality ensures that the recovered coordinate $\mu_j$ is positive.

To check that elimination preserves transversality, differentiate $R_0=g_1f-f_1g$ and $f_1f+g_1g$ at a common zero of $f,g$. This gives
\[
  \begin{pmatrix}\diff R_0\\\diff(f_1f+g_1g)\end{pmatrix}
 =\begin{pmatrix}g_1&-f_1\\f_1&g_1\end{pmatrix}
  \begin{pmatrix}\diff f\\\diff g\end{pmatrix}.
\]
The matrix on the right has determinant $f_1^2+g_1^2>0$. This is also the $\mu_j$ component of $\diff(f_1f+g_1g)$, whereas $R_0$ is independent of $\mu_j$. Hence $\rank\Der_\mu(f,g)=2$ precisely when $\nabla_{x,y,z}R\ne0$. In particular, every simple admissible root in $z$ gives a transverse Hopf point because $\partial_z R\ne0$.

Let $\sigma\in\{-1,1\}$ be the sign of $l_1$ at the transverse Hopf point found in Section~\ref{sec:l1witness}. We call the criticality corresponding to $-\sigma$ the \emph{opposite criticality}. It occurs precisely when $\sigma l_1<0$ somewhere on $\mathcal H$.

If $a$ has a strict sign on the positive quadrant, choose the sign of $R$ so that $a>0$. At a root of $R$, repeated use of $az^2=-bz-c$ reduces the sign test to one involving two bivariate polynomials.
\begin{proposition}\label{prop:pseudorem}
Suppose $a(x,y)>0$ for $x,y>0$ in \eqref{eq:quadraticR}. Substitute $\mu_j=n_*/d_*$ in $\sigma S_j$ and clear denominators by a power of $d_*$. Positive scalar and monomial factors may be removed before or after substitution. Divide the resulting polynomial by $R$ in the variable $z$ and clear denominators in the remainder by a power of $a$. We may divide the coefficients of this remainder by any common polynomial factor in $x,y$ that is positive on the admissible set. For fixed $x,y$, denote the result by $L_*(z)$. Then for some $U,V\in\R[x,y]$,
 \begin{equation}\label{eq:pseudorem}
 L_*(z)=U(x,y)+zV(x,y),\qquad \operatorname{sgn}L_*(z)=\operatorname{sgn}\bigl(\sigma l_1(\mu^{-1})\bigr),
 \end{equation}
where the sign identity holds at every admissible root $z$ of $R$. If $U,V$ have nonnegative coefficients and at least one is nonzero, then $\sigma l_1>0$ at every spectral Hopf point.
\end{proposition}
\begin{proof}
The remainder has degree at most one in $z$ and agrees with the dividend at every root of $R$. The only denominators introduced by the division are powers of $a$. All factors cleared or removed are positive at admissible roots, so \eqref{eq:signidentity} gives \eqref{eq:pseudorem}. Under the coefficient hypothesis, $U+zV>0$ for $x,y,z>0$. Every $h\in\mathcal Z$ gives an admissible root by \eqref{eq:tparam} and \eqref{eq:resultantR}, with $l_1(h)=l_1(\mu^{-1})$.
\end{proof}

The sign identity in \eqref{eq:pseudorem} also applies when $U$ or $V$ has coefficients of both signs.

\subsection{Establishing both criticalities in the same network}\label{sec:newton}

The $135{,}643$ univariate sections of $\Delta$ in the supplementary data yield a transverse Hopf point for each class in Theorem~\ref{thm:main} and a second such point with the opposite sign of $l_1$ for $62{,}091$ classes.

Recall from Section~\ref{sec:signpoly} that eliminating $\mu_j$ gives the equation $R(x,y,z)=0$, where $R$ has degree at most two in $z$. Since a univariate section of $\Delta$ can itself have degree two, we reserve the term \emph{quadratic section} of $R$ for the polynomial in $z$ obtained by fixing $x,y$ at positive rational values in \eqref{eq:quadraticR}. At a simple admissible root, $z$ and $\mu_j=n_*/d_*$ are rational or quadratic algebraic numbers, so we can determine the sign of $S_j$ exactly.

Each strict sign attained by $l_1$ on $\mathcal H$ can be realized at a simple admissible root of a quadratic section of $R$ by choosing the coordinates appropriately. For $h\in\mathcal H$ with $l_1(h)\ne0$, pass to $\mu$ by \eqref{eq:tparam}. Choose $z,\mu_j$, in that order, so that the corresponding two columns of $\Der_\mu(f,g)$ have nonzero determinant. The implicit function theorem gives a positive solution branch over a neighborhood in $x,y$. Along the branch this minor equals $\partial_z R_0=g_1\partial_z f-f_1\partial_z g$. Shrinking the neighborhood preserves both the nonvanishing of the minor and the sign of $l_1$. Any rational pair $(x,y)$ in it gives a simple admissible root.

This argument gives no bound on the denominators of the rational pair, so a finite search can establish existence but cannot in general establish exclusion.

Quadratic sections of $R$ establish both criticalities in $387$ further classes. A single quadratic section suffices if its two admissible roots give opposite signs of $l_1$. Appendix~\ref{app:quadratic} verifies this for class $39{,}082$ with $\mu_2=1/8$ and $\mu_4=1/32$.

To establish the opposite criticality near the boundary of the positive orthant or at infinity, we use a Newton polytope argument. For an unconstrained polynomial, a direction exposing a vertex can make one monomial dominant, as in the multistationarity criterion of~\cite{CFMW}. In a related application to Hopf bifurcations, the authors of~\cite{OSTT} use Newton polytopes to find a positive point satisfying a polynomial equality and a strict polynomial inequality. Here we balance two leading monomials of $\Delta$ to construct a curve in $\mathcal H$ and determine the sign of $l_1$ along it.

Fix an integer weight vector $\gamma\in\mathbb Z^4$ and a nonzero polynomial $P(h)$. For a multi-index $\mathbf m=(m_1,\ldots,m_4)^\top\in\mathbb Z_{\ge0}^4$, let $[h^{\mathbf m}]P$ denote the coefficient of $h^{\mathbf m}=\prod_i h_i^{m_i}$ in $P$. We use the same convention for power series. As $\varepsilon\to0^+$ with $h_i$ proportional to $\varepsilon^{-\gamma_i}$, the dominant monomials maximize $\gamma^\top\mathbf m$. Define the \emph{weighted degree} and \emph{initial form} of $P$ by
\[
 \deg_\gamma(P)=\max_{[h^{\mathbf m}]P\ne0}\gamma^\top\mathbf m,\qquad
 \operatorname{in}_\gamma P=\sum_{\gamma^\top\mathbf m=\deg_\gamma(P)}\bigl([h^{\mathbf m}]P\bigr)h^{\mathbf m}.
\]
The Newton polytope is the convex hull of the exponent vectors of the nonzero terms of $P$. Its face exposed by $\gamma$ consists of the maximizers of $\gamma^\top\mathbf m$. The initial form collects the monomials on this face. We use the same notation for polynomials in $\mu$.

We choose a face with two monomials of opposite signs and vary one coordinate to maintain the cancellation. Fix $k\in\{1,2,3,4\}$ and a vector of positive initial amplitudes $u_0=(u_{1,0},\ldots,u_{4,0})^\top$. For $u=(u_1,\ldots,u_4)^\top\in\pos^4$, set $h_i=u_i\varepsilon^{-\gamma_i}$, with $u_i=u_{i,0}$ for $i\ne k$ and $u_k$ free. Define
\begin{equation}\label{eq:scaledDelta}
 \Delta_{\mathrm{sc}}(\varepsilon,u_k)=\varepsilon^{\deg_\gamma(\Delta)}\Delta(h).
\end{equation}
This polynomial satisfies $\Delta_{\mathrm{sc}}(0,u_k)=(\operatorname{in}_\gamma\Delta)(u)$. To apply the sign test \eqref{eq:signidentity} along the resulting curve, we need the weights of the normalized concentrations in \eqref{eq:tparam}. Recall from \eqref{eq:hurwitz} that $\Delta_2=b_1b_2-b_3$.

\begin{proposition}\label{prop:newton}
Suppose $d_Q>0$ and $\operatorname{in}_\gamma\Delta=a_+h^\alpha-a_-h^\beta$ with $a_+,a_->0$ and distinct exponent vectors $\alpha,\beta\in\mathbb Z_{\ge0}^4$. Choose $k$ and $u_0$ so that $\alpha_k\ne\beta_k$ and $a_+u_0^\alpha=a_-u_0^\beta$. Then there is a curve in $\mathcal H$ of the form
 \[
 h_i(\varepsilon)=u_i(\varepsilon)\varepsilon^{-\gamma_i},\qquad
 u_i(\varepsilon)=u_{i,0}\ (i\ne k),\qquad u_k(0)=u_{k,0},
 \]
for all sufficiently small $\varepsilon>0$, with $u_k$ analytic at zero. Define the exponent $\Lambda$ for the squared frequency and the weight vector $\gamma_\mu=(\gamma_{\mu,1},\ldots,\gamma_{\mu,4})^\top$ for the normalized coordinates by
 \[
 \Lambda=\deg_\gamma(b_1)+\sum_i\gamma_i-\deg_\gamma(\Delta_2),\qquad \gamma_\mu=\Lambda\one-2\gamma.
 \]
Along this curve, write $\omega(\varepsilon)$ for $\omega(h(\varepsilon))$ and recall that $\mu_i(\varepsilon)=\omega(\varepsilon)/h_i(\varepsilon)$. The scaled frequency $\omega_{\mathrm{sc}}(\varepsilon)=\varepsilon^{\Lambda/2}\omega(\varepsilon)$ extends analytically to $\varepsilon=0$ with $\omega_{\mathrm{sc}}(0)>0$. The vector $\mu_0=(\mu_{1,0},\ldots,\mu_{4,0})^\top$ of leading coefficients is given by
\[
 \mu_{i,0}=\lim_{\varepsilon\to0^+}\varepsilon^{\gamma_{\mu,i}/2}\mu_i(\varepsilon)
        =\frac{\omega_{\mathrm{sc}}(0)}{u_{i,0}}.
\]
Suppose $S_j\not\equiv0$. If $(\operatorname{in}_{\gamma_\mu} S_j)(\mu_0)\ne0$, its sign is the sign of $l_1$ for all sufficiently small $\varepsilon>0$. If it vanishes, the first nonzero coefficient, if any, in the expansion of $\varepsilon^{\deg_{\gamma_\mu}(S_j)/2}S_j(\mu(\varepsilon))$ in powers of $\sqrt{\varepsilon}$ gives that sign.
\end{proposition}
\begin{proof}
By \eqref{eq:scaledDelta} and the choice of $u_0$, $\Delta_{\mathrm{sc}}(0,u_{k,0})=0$ and
 \[
 \partial_{u_k}\Delta_{\mathrm{sc}}(0,u_{k,0})=\frac{a_+u_0^\alpha}{u_{k,0}}(\alpha_k-\beta_k)\ne0.
 \]
The analytic implicit function theorem gives $u_k(\varepsilon)$ with $u_k(0)=u_{k,0}$. For sufficiently small $\varepsilon>0$, \eqref{eq:scaledDelta} gives
\[
 0\ne\partial_{u_k}\Delta_{\mathrm{sc}}(\varepsilon,u_k(\varepsilon))
 =\varepsilon^{\deg_\gamma(\Delta)-\gamma_k}\partial_{h_k}\Delta(h(\varepsilon)).
\]
Thus the resulting zeros of $\Delta$ are regular.

On the curve, $\Delta=0$, so \eqref{eq:hurwitz} and \eqref{eq:factor} give
 \[
 \omega^2=b_3/b_1=b_1b_4/\Delta_2.
 \]
The polynomials $b_1,b_4,\Delta_2$ have nonnegative coefficients and are positive along the curve, so their leading terms cannot cancel. Since $b_4=d_Q\Pi(h)$, the leading power of $\varepsilon$ in the last quotient is $-\Lambda$. Thus $\omega_{\mathrm{sc}}(\varepsilon)^2=\varepsilon^\Lambda b_1b_4/\Delta_2$ extends analytically to a positive value at zero. Its positive square root is analytic there as well. We obtain
\[
  \varepsilon^{\gamma_{\mu,i}/2}\mu_i(\varepsilon)=\frac{\omega_{\mathrm{sc}}(\varepsilon)}{u_i(\varepsilon)}.
\]
This proves the formula for $\mu_{i,0}$. After substitution, each term of the scaled polynomial is an analytic function of $\varepsilon$ times a nonnegative integer power of $\sqrt{\varepsilon}$. Only the terms of maximal weight contribute to the constant term $(\operatorname{in}_{\gamma_\mu}S_j)(\mu_0)$. The sign assertion follows from \eqref{eq:signidentity}.
\end{proof}

Proposition~\ref{prop:newton} establishes the opposite criticality in $1{,}584$ further classes. Appendix~\ref{app:newton} illustrates the case of a nonzero constant term in Example~\ref{ex:newton} and then treats cancellation.

Theorem~\ref{thm:nondegenerate} guarantees a nondegenerate Hopf bifurcation in each of the $73{,}552$ classes. We show that the same network can also have a transverse Hopf point at which $l_1$ vanishes.

\begin{example}\label{ex:bothcriticalities}
By Example~\ref{ex:nonzero}, $l_1<0$ at $h^*=(1,\theta_*,1,1)^\top$ in class $3$. Starting from the section in Example~\ref{ex:crossing}, we now allow $h_1$ to vary over all positive real numbers while keeping $h_3=h_4=1$. Write $G(h_2;h_1)$ for the resulting polynomial in $h_2$ and $G_i=G_i(h_1)$ for its coefficients. Equations \eqref{eq:coeffs} and \eqref{eq:hurwitz} give
\begin{align}
 G(h_2;h_1)&=\Delta(h_1,h_2,1,1)=h_2(G_3h_2^2+G_2h_2+G_1),\label{eq:exbothDelta}\\
 G_3&=12h_1^2+14h_1+6,\nonumber\\
 G_2&=12h_1^3+22h_1^2+14h_1+5,\nonumber\\
 G_1&=-2h_1^2-2h_1.\nonumber
\end{align}
Since $G_3,G_2>0$ and $G_1<0$ for all $h_1>0$, the unique positive root is
\[
 h_2=\frac{-2G_1}{G_2+\sqrt{G_2^2-4G_3G_1}}.
\]
At this root, $\partial_{h_2}G(h_2;h_1)=h_2(2G_3h_2+G_2)>0$. Thus $(h_1,h_2,1,1)^\top$ traces a smooth curve in $\mathcal H$. At $h_1=1$ we recover $h_2=\theta_*$ from \eqref{eq:class3root}. At $h_1=2$ the quadratic factor is $82h_2^2+217h_2-12$. Table~\ref{tab:bothwitness} gives the exact roots and the enclosures of $l_1$ from \eqref{eq:l1adj}.
\begin{table}[htbp]
\centering\small
\caption{Hopf criticalities at two points in class $3$.}\label{tab:bothwitness}
\begin{tabular*}{\linewidth}{@{\extracolsep{\fill}}clll@{}}
\toprule
$h_1$ & $h_2$ & Enclosure for $l_1$ & Criticality\\\midrule
1 & $(\sqrt{3321}-53)/64$ & $[-0.016392421,-0.016392420]$ & Supercritical\\
2 & $(\sqrt{51025}-217)/164$ & $[0.031757078,0.031757079]$ & Subcritical\\\bottomrule
\end{tabular*}
\end{table}

The opposite signs in Table~\ref{tab:bothwitness} establish both criticalities for class $3$. Since the two points lie on the same curve in $\mathcal H$, continuity also gives a transverse Hopf point with $l_1=0$ for some $1<h_1<2$. Opposite signs on distinct connected components of $\mathcal H$ alone would not imply such a zero.
\end{example}

\subsection{Excluding one criticality by global sign bounds}\label{sec:bernstein}

Recall that $\sigma$ is the sign of $l_1$ at the transverse Hopf point certified in Section~\ref{sec:l1witness}. For each of the $9{,}490$ remaining classes, it suffices to rule out $\sigma l_1<0$ on $\mathcal H$ to exclude the opposite criticality. We seek the stronger conclusion $\sigma l_1>0$ throughout $\mathcal Z$ because it allows us to omit the gradient condition.

Assume $a(x,y)>0$ for $x,y>0$ in \eqref{eq:quadraticR}. Recall from Section~\ref{sec:signpoly} that $n_*$ is the numerator of the recovered coordinate $\mu_j$ and that $L_*(z)=U+zV$ has the sign of $\sigma l_1$ at every admissible root of $R$. Strict positivity of $\sigma l_1$ on $\mathcal Z$ is therefore equivalent to the infeasibility of
\begin{equation}\label{eq:semialgebraic}
 x,y,z>0,\qquad R(z)=0,\qquad n_*>0,\qquad U+zV\le0.
\end{equation}
A solution with $U+zV=0$ or $\nabla_{x,y,z}R=0$ would disprove strict positivity without establishing the opposite criticality. A solution with $U+zV<0$ and $\nabla_{x,y,z}R\ne0$ certifies that criticality.

When the coefficient test in Proposition~\ref{prop:pseudorem} is inconclusive, we divide the positive $(x,y)$ quadrant into regions. In each region we either exclude admissible roots or prove $L_*>0$ at every such root. For instance, if $R$ has two real roots, Vieta's formulas allow us to test the sum and product of the two values of $L_*$ without computing the roots. If both quantities are positive, so are both values.

Proposition~\ref{prop:localrules} in Appendix~\ref{app:local} gives the regional tests. We verify the resulting bivariate inequalities by coefficient signs, Bernstein bounds or weighted AM--GM (Appendix~\ref{app:positivity}). The supplementary data specify the coordinates and inequalities for each successful verification.

\Needspace*{7\baselineskip}
We first show how the coefficient test alone can exclude subcritical Hopf bifurcations.

\begin{example}\label{ex:neg}
 Class $43{,}045$ is represented by
 \[
 \N=\begin{pmatrix}-1&0&1&0&0\\0&0&0&-1&1\\0&1&-1&0&0\\1&0&1&0&-1\end{pmatrix},\qquad
 \Y=\begin{pmatrix}1&1&0&0&0\\1&0&1&1&0\\0&0&1&0&0\\0&0&0&0&1\end{pmatrix}.
 \]
The section $\Delta(\theta,1,1,1)=36-52\theta-32\theta^2-4\theta^3$ has a unique positive root, which is simple. At this root $-0.015648580<l_1<-0.015648579$, so a supercritical Hopf bifurcation occurs.

Take $\sigma=-1$, $j=3$ and $(x,y,z)=(\mu_2,\mu_4,\mu_1)$. Eliminating $\mu_3$ as in Section~\ref{sec:signpoly} gives the leading coefficient in \eqref{eq:quadraticR},
\[
 a(x,y)=x^2y^2+4x^2+6xy+4y^2>0\qquad (x,y>0).
\]
With the normalization in the supplementary data, all $280$ nonzero coefficients of $U$ and all $299$ of $V$ are positive. Thus $U+zV>0$ for all $x,y,z>0$, so we need no further bounds on the admissible roots. Proposition~\ref{prop:pseudorem} gives $l_1<0$ throughout $\mathcal Z$, ruling out subcritical Hopf bifurcations.
\end{example}

\Needspace{11\baselineskip}
When the coefficient test is inconclusive, restricting the range of $xy$ can help. We illustrate how a change of variables on this range and completion of the square give $l_1>0$ throughout $\mathcal Z$.

\begin{example}\label{ex:sonc}
 Class $2{,}311$ is represented by
 \[
 \N=\begin{pmatrix}-1&-1&0&1&1\\-1&0&0&0&1\\0&-1&1&-1&1\\1&0&0&-1&0\end{pmatrix},\qquad
 \Y=\begin{pmatrix}1&1&0&0&0\\1&1&1&0&0\\1&1&0&1&0\\0&1&1&1&1\end{pmatrix}.
 \]
 For $h=(1,1,\theta,1)^\top$, the univariate section of $\Delta$ is $G(\theta)=\theta(24\theta^2+40\theta-8)$. At its unique positive root, which is simple, $0.061666885<l_1<0.061666886$. Take $\sigma=1$, $j=3$ and $(x,y,z)=(\mu_1,\mu_4,\mu_2)$.

The equation $g=0$ gives $\mu_3=n_*/d_*$. In the notation of \eqref{eq:quadraticR}, we obtain
 \begin{align*}
 a&=2x^2y^2+2x^2+4xy+6y^2+1,\\
 b&=4x^2y+6xy^2-x-y,\\
 c&=2x^2y^2-xy,\\
 n_*&=y+(1-2xy)z,\qquad d_*=xy+xz+2yz.
 \end{align*}
For $xy\ge1/2$ we have $c\ge0$ and $b=x(4xy-1)+y(6xy-1)>0$, so no positive root exists. For $xy<1/2$ we have $c<0$ and $n_*>0$ at the unique positive root. Thus we need a sign bound only in the region $0<xy<1/2$.

Use the subscript $\mathrm T$ for quantities transformed to the positive quadrant. The substitution $y_{\mathrm T}=2xy/(1-2xy)$ maps this region onto $x,y_{\mathrm T}>0$, with $y=y_{\mathrm T}/[2x(1+y_{\mathrm T})]$. For the polynomials $U,V$ in the supplementary data, set
\[
 U_{\mathrm T}=\frac{2^{18}x^{25}(1+y_{\mathrm T})^{31}}{y_{\mathrm T}}\,U(x,y),\qquad
 V_{\mathrm T}=2^{18}x^{26}(1+y_{\mathrm T})^{31}V(x,y).
\]
Both factors multiplying $U$ and $V$ are positive. It therefore suffices to prove that $U_{\mathrm T}$ and $V_{\mathrm T}$ are positive. In the variables $(x,y_{\mathrm T})$ each has just one negative coefficient, $-3264$, on $x^8y_{\mathrm T}^{17}$ and $x^8y_{\mathrm T}^{18}$, respectively. Define
 \begin{equation}\label{eq:shortsonc}
 C_U=\frac{816}{5}x^4y_{\mathrm T}^{13}(10x^4-y_{\mathrm T}^4)^2,\qquad C_V=y_{\mathrm T} C_U.
 \end{equation}
In $U_{\mathrm T}$, the coefficients at $(12,13)$ and $(4,21)$ are $16384$ and $432$. In $V_{\mathrm T}$, the coefficients at $(12,14)$ and $(4,22)$ are the same. The middle terms of $C_U,C_V$ cancel the negative terms on subtraction, using only $16320$ and $816/5$ of the two positive coefficients in each polynomial. Thus $U_{\mathrm T}-C_U$ and $V_{\mathrm T}-C_V$ are nonzero with nonnegative coefficients. Hence $U,V>0$ wherever the root is admissible. By \eqref{eq:pseudorem}, $l_1>0$ on $\mathcal Z$, so only subcritical Hopf bifurcations occur.
\end{example}

\subsection{Partial classification by criticality}\label{sec:partial}

If several methods establish that $l_1$ takes both signs on $\mathcal H$ for a given class, we count that class only under the first such method.

\begin{theorem}\label{thm:criticality}
Among the $73{,}552$ classes in Theorem~\ref{thm:nondegenerate}, at least $64{,}062$ admit both supercritical and subcritical Hopf bifurcations. In $117$ further classes, $l_1<0$ at every spectral Hopf point, and in another $161$ classes, $l_1>0$ at every spectral Hopf point.
\end{theorem}
\begin{proof}
The three disjoint groups in Section~\ref{sec:newton} give
\[
 62{,}091+387+1{,}584=64{,}062
\]
classes in which $l_1$ takes both signs on $\mathcal H$, certified by univariate sections of $\Delta$, quadratic sections of $R$ and constrained Newton expansions, respectively. The strict sign certificates of Section~\ref{sec:bernstein} cover $278$ other classes, with $l_1<0$ throughout $\mathcal Z$ in $117$ and $l_1>0$ throughout $\mathcal Z$ in $161$. Each of these classes admits a transverse Hopf point by Theorem~\ref{thm:main}, so exactly one criticality occurs in each.
\end{proof}

Table~\ref{tab:l1final} records each criticality separately for the classes in Theorem~\ref{thm:nondegenerate}. An entry marked \emph{Open} means that the corresponding criticality has neither been established nor excluded. Recall from \eqref{eq:hopfset} that $\mathcal Z$ parametrizes spectral Hopf points and $\mathcal H$ the transverse ones.

\begin{table}[htbp]
\centering\small
\caption{Attainable Hopf criticalities in the $73{,}552$ classes.}\label{tab:l1final}
\begin{tabular*}{\linewidth}{@{\extracolsep{\fill}}llrl@{}}
\toprule
Supercritical & Subcritical & Classes & Certified behavior of $l_1$\\\midrule
Exists & Exists & 64,062 & Both signs on $\mathcal H$ (Section~\ref{sec:newton})\\
Exists & Excluded & 117 & Negative on $\mathcal Z$ (Section~\ref{sec:bernstein})\\
Excluded & Exists & 161 & Positive on $\mathcal Z$ (Section~\ref{sec:bernstein})\\\midrule
Exists & Open & 2,618 & Negative at some point of $\mathcal H$\\
Open & Exists & 6,594 & Positive at some point of $\mathcal H$\\\midrule
\multicolumn{2}{@{}l}{Total} & 73,552 &\\\bottomrule
\end{tabular*}
\end{table}

The first three rows of Table~\ref{tab:l1final} determine all attainable criticalities for $64{,}340$ classes. The number of classes admitting both criticalities is at least $64{,}062$ and at most $73{,}552-117-161=73{,}274$.
For the $2{,}618+6{,}594=9{,}212$ classes in the last two rows, the attainability of the opposite criticality remains open.

The next example shows why identifying a unique admissible root for each feasible pair $(x,y)$ can still leave the opposite criticality open.

\begin{example}\label{ex:hard}
Class $42{,}150$ is among the $6{,}594$ classes in the last group of Table~\ref{tab:l1final}. It is represented by
 \[
 \N=\begin{pmatrix}-1&0&1&-1&1\\1&0&-1&0&0\\1&0&1&0&-1\\1&1&0&0&-1\end{pmatrix},\qquad
 \Y=\begin{pmatrix}1&1&0&1&0\\0&1&1&0&1\\0&0&0&0&1\\0&0&0&1&1\end{pmatrix}.
 \]
At the unique positive root of the univariate section $G(\theta)=\Delta(\theta,1,1,1)=\theta(84\theta^2+112\theta-20)$, we have $G'(\theta)>0$ and $0.00417267959<l_1<0.00417267962$. Thus a subcritical Hopf bifurcation occurs.

To test for a supercritical bifurcation, take $j=1$ and $(x,y,z)=(\mu_3,\mu_4,\mu_2)$. Solving $g=0$ in \eqref{eq:fg} and imposing $R_0=0$ in \eqref{eq:resultantR} gives
 \begin{align}
 \mu_1&=\frac{z(4-3xy)}{xy+2xz+2yz},\label{eq:hardchart}\\
 R(z)&=(3x^2y^2+12x^2+16xy+8y^2)z^2-2xy^2z-4xy=0.\label{eq:hardR}
 \end{align}
For $x,y>0$ we have $a>0$ and $c<0$ in \eqref{eq:hardR}, so the positive root $z_+(x,y)$ is unique and simple. By \eqref{eq:hardchart}, it is admissible exactly when $xy<4/3$ and then gives a transverse Hopf point. By \eqref{eq:pseudorem} with $\sigma=1$, a supercritical Hopf bifurcation occurs if and only if
\[
 U(x,y)+z_+(x,y)V(x,y)<0
 \quad\text{for some }x,y>0\text{ with }xy<4/3.
\]
With the normalization in the supplementary data, $U+zV$ has $497$ terms and total degree $51$. Both $U$ and $V$ have coefficients of both signs. Ruling out a supercritical bifurcation requires proving $U+z_+V\ge0$ on the entire branch, including the regimes $xy\to4/3$ and $x$ or $y$ tending to infinity. Whether the expression ever becomes negative remains open.
\end{example}

\section{Discussion}\label{sec:conclusion}
In this paper, we have provided a answer to Question~\ref{q:smallest} for zero-one networks by classifying all minimal zero-one networks admitting a nondegenerate Hopf bifurcation at a positive steady state.
For the minimum size established in~\cite{TW}, namely four species, five reactions and stoichiometric rank four, we enumerated $3{,}213{,}813$ natural equivalence classes admitting a positive steady state (Section~\ref{sec:enum}).
We derived a necessary and sufficient condition for the existence of a transverse Hopf point in terms of the determinant of the core matrix and the regular positive zeros of the third Hurwitz determinant (Theorem~\ref{thm:regular}).
Exactly $73{,}552$ classes satisfy this condition (Theorem~\ref{thm:main}).
In each of these classes, we established the existence of a nondegenerate Hopf bifurcation that can be induced by varying a single rate constant while keeping the others fixed (Theorem~\ref{thm:nondegenerate}).
By reducing the determination of the sign of the first Lyapunov coefficient to a constrained polynomial sign problem, we further determined all attainable criticalities for $64{,}340$ of these classes.
Of these, $64{,}062$ admit both supercritical and subcritical Hopf bifurcations, $117$ admit only supercritical Hopf bifurcations and $161$ admit only subcritical Hopf bifurcations (Theorem~\ref{thm:criticality}).
Taking into account the classes for which only one criticality has been established, at least $66{,}797$ classes admit a supercritical Hopf bifurcation (Table~\ref{tab:l1final}).
Since the two eigenvalues outside the critical pair have negative real parts, each of these classes admits orbitally asymptotically stable periodic orbits.

By Theorem~\ref{thm:nondegenerate}, every minimal zero-one network admitting a transverse Hopf point also admits a nondegenerate Hopf bifurcation.
Our proof establishes this implication by considering each natural equivalence class separately.
Full stoichiometric rank and a one-dimensional flux cone alone are insufficient to guarantee this implication.
Indeed, the authors of~\cite{BB} exhibited a bimolecular network with both properties that admits transverse Hopf points but for which the first Lyapunov coefficient $l_1$ vanishes at every such point.
It remains an open problem to explain, directly in terms of the stoichiometric matrix $\N$ and the reactant matrix $\Y$, why this phenomenon cannot occur in minimal zero-one networks.

For each of the $9{,}212$ classes in the last two rows of Table~\ref{tab:l1final}, we have established the occurrence of one criticality, and it remains open whether the other also occurs.
One possible approach is to relax the strict sign conditions in Section~\ref{sec:bernstein}.
Indeed, since a nondegenerate Hopf bifurcation requires $l_1\ne0$, the presence of transverse Hopf points at which $l_1=0$ is compatible with the occurrence of only one criticality.
Thus, to exclude supercritical (respectively, subcritical) Hopf bifurcations, it suffices to prove that $l_1\ge0$ (respectively, $l_1\le0$) at every transverse Hopf point.
For instance, in Example~\ref{ex:hard}, establishing $l_1\ge0$ along the entire unbounded branch described by~\eqref{eq:hardchart}--\eqref{eq:hardR} would rule out supercritical Hopf bifurcations.

All $25$ dynamical equivalence classes of minimal bimolecular networks admitting both criticalities also admit a Bautin bifurcation~\cite{BB}.
This implication fails for some planar quadratic networks~\cite{BBHplanar} and remains open for minimal zero-one networks.
In Example~\ref{ex:bothcriticalities}, the change of sign along a curve of transverse Hopf points guarantees a zero of $l_1$.
At such a zero, a Bautin bifurcation further requires a nonzero second Lyapunov coefficient and independent first-order variation of $l_1$ and the real part of the critical eigenvalue with respect to two rate constants~\cite{Kuz}.

\medskip
\noindent\hypertarget{supplementary-material}{\textit{Supplementary material.}}
The data supporting the classification are available at\newline
\url{https://github.com/KaizhangWang/454-zero-one-network-classification}.

\appendix
\section{Nonnegativity of the normalized third Hurwitz determinant}\label{app:exceptional}

We prove the nonnegativity of $\widetilde{\Delta}$ on $\pos^4$ for the $27$ types in Table~\ref{tab:types}. Recall from Section~\ref{sec:residual} that $\widetilde{\Delta}(w)=\Delta(h)$ with $w_i=\delta_i h_i$ and $\delta_i=-q_{ii}>0$. Section~\ref{app:amgm} gives AM--GM certificates for $24$ types. For types $15$ and $16$ we complete the square (Section~\ref{app:square}), and for type $18$ we split the range of $w_4/w_3$ into four intervals (Section~\ref{app:intervals}).

\subsection{AM--GM certificates for 24 types}\label{app:amgm}

We bound the absolute value of each term with a negative coefficient by a sum of terms with positive coefficients. In each bound, the exponent vector of the negative term is a convex combination of the exponent vectors of the positive terms. For a vector of variables $\boldsymbol{\zeta}=(\zeta_1,\ldots,\zeta_d)^\top$ and a multi-index $\alpha\in\mathbb Z_{\ge0}^d$, write $\boldsymbol{\zeta}^\alpha=\prod_i\zeta_i^{\alpha_i}$.

\begin{lemma}\label{lem:amgm}
For a positive integer $N$, let $\alpha^{(1)},\ldots,\alpha^{(N)},\beta\in\mathbb Z_{\ge0}^d$, let $\pi_1,\ldots,\pi_N$ be positive rational weights, and let $\eta_1,\ldots,\eta_N$ be positive rational numbers satisfying
\[
 \sum_{j=1}^N\pi_j=1,\qquad
 \sum_{j=1}^N\pi_j\alpha^{(j)}=\beta,
 \qquad \prod_{j=1}^N \eta_j^{\pi_j}=1.
\]
Then the polynomial
\begin{equation}\label{eq:amgm}
 \sum_{j=1}^N\pi_j\eta_j \boldsymbol{\zeta}^{\alpha^{(j)}}-\boldsymbol{\zeta}^\beta
\end{equation}
is nonnegative for all $\boldsymbol{\zeta}\in\pos^d$.
\end{lemma}
\begin{proof}
Apply weighted AM--GM to $\eta_j\boldsymbol{\zeta}^{\alpha^{(j)}}$. Their weighted geometric mean is $\boldsymbol{\zeta}^\beta$.
\end{proof}

With $\boldsymbol{\zeta}=w$, an AM--GM certificate expresses $\widetilde{\Delta}$ as a nonnegative rational combination of polynomials of the form \eqref{eq:amgm} plus a polynomial with nonnegative coefficients. To check the product condition in Lemma~\ref{lem:amgm}, we raise both sides to a common denominator of the weights and compare the resulting rational numbers.

The next example shows how two AM--GM inequalities with equal weights can jointly account for a single negative coefficient of $\widetilde{\Delta}$.

\begin{example}\label{ex:pair}
For type $11$ in Table~\ref{tab:types}, the coefficient of $w_1^2w_2^2w_3w_4$ in $\widetilde{\Delta}$ is $-11/6$. To bound this negative term, observe that $(2,2,1,1)^\top$ is the midpoint of $(3,1,0,2)^\top$ and $(1,3,2,0)^\top$. With $\pi_1=\pi_2=1/2$ and $(\eta_1,\eta_2)=(4/3,3/4)$, Lemma~\ref{lem:amgm} gives
\[
 \tfrac23 w_1^3w_2w_4^2+\tfrac38 w_1w_2^3w_3^2-w_1^2w_2^2w_3w_4\ge0.
\]
A second pair with the same midpoint gives
\[
 \tfrac15 w_1^2w_2^2w_3^2+\tfrac54 w_1^2w_2^2w_4^2-w_1^2w_2^2w_3w_4\ge0.
\]
Multiplying these inequalities by $34/45$ and $97/90$, respectively, accounts for the entire negative coefficient since $34/45+97/90=11/6$. Three further pairs, listed in the supplementary data, account for the other negative coefficients. Subtracting all five weighted polynomials from $\widetilde{\Delta}$ leaves only nonnegative coefficients.
\end{example}

Equal-weight pairs as in Example~\ref{ex:pair} suffice for $21$ types. Types $22$ and $25$ also use triples with weights $(1/4,1/2,1/4)$, and type $27$ uses pairs with weights $1/3$ and $2/3$. The supplementary data give the certificates for all $24$ types.

\subsection{Completing the square for types 15 and 16}\label{app:square}

We use the following divisibility property both here and in Section~\ref{app:intervals}. If $\widetilde{c}_k=0$, then $c_k=0$ by \eqref{eq:normalized}, so $h_k$ divides both $b_3(h)$ and $b_4(h)$ in \eqref{eq:coeffs}. By \eqref{eq:hurwitz}, $h_k$ divides $\Delta(h)$. Thus $w_k$ divides $\widetilde{\Delta}(w)$, and division by $w_k>0$ preserves its sign.

Types $15$ and $16$ correspond to $\widetilde{p}_{12}=1/4$ and $1/2$, respectively, in the family below. Since $\widetilde{c}_3=0$ and $\deg_{w_3}\widetilde{\Delta}\le3$, write $\widetilde{\Delta}(w)/w_3=A_2w_3^2+A_1w_3+A_0$ with coefficients independent of $w_3$.

\begin{proposition}\label{prop:family}
Suppose
\[
 \widetilde{p}=(\widetilde{p}_{12},1,1,1,1,1),\quad \widetilde{c}=(1,2,0,\widetilde{p}_{12}),\quad \widetilde{d}_Q=4\widetilde{p}_{12},
 \qquad 0<\widetilde{p}_{12}\le\tfrac12,
\]
where the pair entries are ordered lexicographically. Then $\widetilde{\Delta}(w)>0$ on $\pos^4$.
\end{proposition}
\begin{proof}
Substituting the given entries into the normalized forms of \eqref{eq:coeffs} and \eqref{eq:hurwitz} gives
\begin{align*}
 A_2={}&(3-3\widetilde{p}_{12})w_4w_1w_2+\widetilde{p}_{12}w_1w_2(w_1+w_2)+2w_4^2w_1+w_4^2w_2+2w_4w_1^2+w_4w_2^2,\\
 A_1={}&(5-7\widetilde{p}_{12})(w_4^2w_1w_2+w_4w_1^2w_2)+(4-6\widetilde{p}_{12})w_4w_1w_2^2\\
 &+\widetilde{p}_{12}w_1w_2(w_1+w_2)^2+2w_4^3w_1+w_4^3w_2\\
 &+2w_4^2w_1^2+2w_4^2w_2^2+2w_4w_1^3+w_4w_2^3,\\
 A_0={}&(w_4+w_1+w_2)\left[\left((\widetilde{p}_{12}w_1-w_4)w_2-\frac{w_4w_1}{2}\right)^2
 +\frac74w_4^2w_1^2+(2-4\widetilde{p}_{12})w_4^2w_1w_2\right].
\end{align*}
For $0<\widetilde{p}_{12}\le1/2$, the coefficients of $A_2$ and $A_1$ are nonnegative. The square in $A_0$ and the term with factor $2-4\widetilde{p}_{12}$ are also nonnegative, while $\tfrac74w_4^2w_1^2>0$. Hence $A_0>0$ and $\widetilde{\Delta}(w)>0$.
\end{proof}

\subsection{Bounds on four intervals for type 18}\label{app:intervals}

For type $18$, $\widetilde{c}_2=0$, so $w_2$ divides $\widetilde{\Delta}$ as in Section~\ref{app:square}. Homogeneity of degree six allows us to divide $w$ by $w_3$, so $w_3=1$ and the fourth coordinate represents the ratio $w_4/w_3$ in Table~\ref{tab:final}. Set $\mathcal B=36\widetilde{\Delta}(w_1,w_2,1,w_4)/w_2$ to clear denominators.

\begin{proposition}\label{prop:interval}
For the normalized signature
\[
 \widetilde{p}=(0,\tfrac23,\tfrac23,1,1,1),\qquad
 \widetilde{c}=(1,0,\tfrac16,\tfrac23),\qquad \widetilde{d}_Q=1,
\]
one has $\widetilde{\Delta}(w)>0$ on $\pos^4$.
\end{proposition}
\begin{proof}
Substituting these entries into the normalized forms of \eqref{eq:coeffs} and \eqref{eq:hurwitz} gives
\begin{align*}
 \mathcal B={}&4(w_4-2)^2w_1^3+3(3w_4-4)(w_4-2)w_1^2w_2\\
 &+2(w_4-2)(2w_4^2-5w_4-4)w_1^2+6(w_4^2-w_4+4)w_1w_2^2\\
 &+6(w_4^3+3w_4^2+3w_4+4)w_1w_2+6w_4(-w_4^2+7w_4+2)w_1\\
 &+36w_4(w_4+1)w_2^2+36w_4(w_4+1)^2w_2+36w_4^2(w_4+1).
\end{align*}
Only the coefficients of $w_1^2w_2$, $w_1^2$ and $w_1$ can change sign. We consider four intervals.

\emph{Case 1 ($0<w_4\le2$).} The first, second and fourth terms combine into $w_1$ times
\[
 4(w_4-2)^2w_1^2+3(3w_4-4)(w_4-2)w_1w_2+6(w_4^2-w_4+4)w_2^2.
\]
As a form in $(w_4-2)w_1$ and $w_2$, this is positive definite since $96(w_4^2-w_4+4)-9(3w_4-4)^2=15(w_4+4)^2>0$. All remaining terms are nonnegative. In particular, $w_4-2\le0$ and $2w_4^2-5w_4-4<0$. The constant term is positive.

\emph{Case 2 ($2\le w_4\le4$).} Only the coefficient of $w_1^2$ can be negative. On this interval, $2w_4^2-5w_4-4\ge-6$ and $6w_4(-w_4^2+7w_4+2)\ge144$. Both functions are increasing, since $4w_4-5>0$ and $-3w_4^2+14w_4+2>0$. The $w_1^2$ term is therefore bounded below by $-12(w_4-2)w_1^2$. By AM--GM,
\[
 4(w_4-2)^2w_1^3+144w_1\ge48(w_4-2)w_1^2\ge12(w_4-2)w_1^2.
\]
The positive constant term gives $\mathcal B>0$.

\emph{Case 3 ($4\le w_4\le7$).} All coefficients are nonnegative and the constant term is positive.

\emph{Case 4 ($w_4\ge7$).} Only the coefficient of $w_1$ can be negative. It is at least $-6w_4^3$, and the constant term is at least $36w_4^3$. The coefficient of $w_1^2$ exceeds $w_4^3$ because
\[
 2(w_4-2)(2w_4^2-5w_4-4)-w_4^3=3w_4^2(w_4-6)+12w_4+16>0.
\]
Hence $\mathcal B\ge w_4^3(w_1^2-6w_1+36)=w_4^3((w_1-3)^2+27)>0$. Thus $\mathcal B>0$ in all four cases, proving the claim.
\end{proof}

\section{Enumeration data and normalized signatures}\label{app:types}

Section~\ref{app:comparison} records the enumeration counts and compares the classes in Theorem~\ref{thm:main} with the list accompanying~\cite{TW}. Section~\ref{app:signatures} lists the normalized signatures from Section~\ref{sec:residual} and the corresponding exclusion methods from Appendix~\ref{app:exceptional}.

\subsection{Enumeration counts and comparison with Tang and Wang's list}\label{app:comparison}
Table~\ref{tab:enum} gives the counts for Section~\ref{sec:matrices}. Recall that $S(r)$ consists of the possible rows orthogonal to $r$, and $\operatorname{Stab}(r)$ consists of column permutations fixing $r$. Before the dimension and rank tests, $\sum_r\binom{|S(r)|}{4}$ counts all four-row subsets, with $r$ ranging over the sorted primitive positive integer vectors in $\{1,\ldots,16\}^5$. The last two rows summarize the primitive positive kernel vectors of the canonical matrices.

\begin{table}[htbp]
\centering\small
\caption{Enumeration of stoichiometric matrices.}\label{tab:enum}
\begin{tabular}{@{}lr@{}}\toprule
 Enumeration step or statistic & Count\\\midrule
 Sorted positive integer vectors ($r_j\le16$) & 15,504\\
 Sorted primitive positive integer vectors & 14,566\\
 Sorted primitive positive integer vectors $r$ with $|S(r)|\ge4$ & 11,362\\
 Four-row subsets of $S(r)$ before the rank test & 3,024,019\\
 Matrices of full row rank before reduction by $\operatorname{Stab}(r)$ & 288,080\\
 Canonical stoichiometric matrices & 22,155\\\midrule
 Distinct primitive positive kernel vectors of canonical matrices & 113\\
 Largest entry of these kernel vectors & 10\\\bottomrule
\end{tabular}
\end{table}

Recall from Section~\ref{sec:compatible} that $\operatorname{Aut}(\N)$ consists of the permutation pairs preserving $\N$. Table~\ref{tab:aut} shows that $22{,}155-20{,}123=2{,}032$ matrices have nontrivial automorphisms. Only these can have distinct but equivalent completions (Proposition~\ref{prop:burnside}).

\begin{table}[htbp]
\centering\small
\caption{Canonical matrices by order of the automorphism group.}\label{tab:aut}
\begin{tabular}{@{}rrrrrrrr@{}}\toprule
 Group order & 1 & 2 & 3 & 4 & 6 & 8 & 24\\\midrule
 Matrices & 20,123 & 1,892 & 6 & 42 & 84 & 2 & 6\\\bottomrule
\end{tabular}
\end{table}

We compared our representatives with the $35{,}169$ entries in \href{https://github.com/KaizhangWang/All4s5mCRNs/blob/b9c90f81b5519b1155b04001bc7b1e56e615b10c/all4s5mReactionswithHB.txt}{\texttt{all4s5mReactionswithHB.txt}} from the supplementary material of~\cite{TW}. For each of the $24$ species orders, we sort the five pairs of corresponding columns of $\Y$ and $\N+\Y$ lexicographically. The least of these lists identifies the class under Definition~\ref{def:natural}.

After identifying naturally equivalent networks, we obtained $29{,}946$ distinct classes, of which $26{,}016$ occur in Theorem~\ref{thm:main}. Recall from \eqref{eq:minors} that $c_i=-\det Q[\widehat i]$. Of the remaining $3{,}930$ classes, Corollary~\ref{cor:first} excludes $704$ with $\max_i c_i\le0$, Theorem~\ref{thm:lower} excludes $3{,}063$, and the types in Table~\ref{tab:types} account for $163$. Conversely, $47{,}536$ of the $73{,}552$ classes in Theorem~\ref{thm:main} have no representative in the published list.

Two observations help explain the discrepancy. The row and column counts of $-1,0,1$ distinguish only $8{,}436$ groups among the $22{,}155$ canonical matrices of Section~\ref{sec:matrices}. Up to relabeling, entry $2{,}234$ uses matrix $18{,}346$, while matrix $1{,}349$ has the same counts and is absent from the list. Also, coefficients of both signs in $\Delta$ do not guarantee a transverse Hopf point (Example~\ref{ex:compensate}).

Two entries illustrate the correspondence. The network used in~\cite{TW} to show that the minimum size is attained appears as entry $8{,}874$ with the species and reactions in a different order. To obtain our representative of class $18{,}576$, read the species and reactions in orders $(2,4,1,3)$ and $(4,5,1,2,3)$ in the printed example, or $(1,4,3,2)$ and $(4,1,2,3,5)$ in the list. Entry $21{,}054$ represents class $3$ of Example~\ref{ex:crossing}.

\subsection{Normalized signatures and exclusion methods for the 27 types}\label{app:signatures}
Recall from Section~\ref{sec:residual} that a type is a normalized signature $(\widetilde{p},\widetilde{c},\widetilde{d}_Q)$ up to species permutation. The $27$ types in Table~\ref{tab:types} account for the $482$ classes covered by the last four exclusion criteria in Table~\ref{tab:final}. We use the pair order $(12,13,14,23,24,34)$ of \eqref{eq:minors} for $\widetilde{p}$ and the index order $(1,2,3,4)$ for $\widetilde{c}$.

In the last column, \emph{Pair} and \emph{Weighted} distinguish the two kinds of AM--GM certificates in Appendix~\ref{app:amgm}. The former use only equal-weight pairs as in Example~\ref{ex:pair}, and the latter use at least one inequality with unequal weights. The entries \emph{Square} and \emph{Interval} refer to Propositions~\ref{prop:family} and~\ref{prop:interval}, respectively.
\begin{table}[!htbp]
\centering\footnotesize\renewcommand{\arraystretch}{1.08}
\caption{Normalized signatures and exclusion methods for the $27$ types.}\label{tab:types}
\begin{tabular*}{\linewidth}{@{\extracolsep{\fill}}rlllrl@{}}
\toprule
Type & $\widetilde{p}$ & $\widetilde{c}$ & $\widetilde{d}_Q$ & Classes & Exclusion method\\\midrule
1 & $(0,1,1,1,1,1)$ & $(1,1,1/3,1/3)$ & $1$ & 48 & \hyperref[lem:amgm]{Pair} \\
2 & $(0,1/3,1,1/3,1,2/3)$ & $(1/3,1/3,1/3,1/9)$ & $1/3$ & 32 & \hyperref[lem:amgm]{Pair} \\
3 & $(0,1,1,1,1,1)$ & $(1,1,1/2,1)$ & $2$ & 32 & \hyperref[lem:amgm]{Pair} \\
4 & $(0,1,1,1,1,0)$ & $(1,1,1,1)$ & $3$ & 6 & \hyperref[lem:amgm]{Pair} \\
5 & $(0,1,1,1,3/2,1/2)$ & $(3/2,1,1,1)$ & $3$ & 16 & \hyperref[lem:amgm]{Pair} \\
6 & $(0,1,1,1,1,1/2)$ & $(1,1,1/2,1)$ & $2$ & 16 & \hyperref[lem:amgm]{Pair} \\
7 & $(0,2/3,1,1,1,1)$ & $(1,2/3,1/3,1/3)$ & $1$ & 16 & \hyperref[lem:amgm]{Pair} \\
8 & $(0,1/3,1/2,1/3,1,1)$ & $(1/3,1/6,1/2,1/9)$ & $1/3$ & 16 & \hyperref[lem:amgm]{Pair} \\
9 & $(0,1,1,1,1,1)$ & $(1,2,1/2,1)$ & $2$ & 16 & \hyperref[lem:amgm]{Pair} \\
10 & $(0,1,1,1,3/2,1)$ & $(2,1,5/6,1/3)$ & $2$ & 16 & \hyperref[lem:amgm]{Pair} \\
11 & $(0,1,1,1,3/2,1)$ & $(11/6,1,1,1/3)$ & $2$ & 16 & \hyperref[lem:amgm]{Pair} \\
12 & $(0,1,4/3,3/2,1,3/2)$ & $(2,13/6,1/3,5/6)$ & $2$ & 16 & \hyperref[lem:amgm]{Pair} \\
13 & $(0,1,1,1,3/2,2/3)$ & $(4/3,1,1,1/3)$ & $2$ & 16 & \hyperref[lem:amgm]{Pair} \\
14 & $(0,2/3,4/3,1,1,1)$ & $(1,4/3,1/3,1/3)$ & $1$ & 16 & \hyperref[lem:amgm]{Pair} \\
15 & $(1/4,1,1,1,1,1)$ & $(1,2,0,1/4)$ & $1$ & 16 & \hyperref[prop:family]{Square} \\
16 & $(1/2,1,1,1,1,1)$ & $(1,2,0,1/2)$ & $2$ & 16 & \hyperref[prop:family]{Square} \\
17 & $(0,1/2,1,1,1,1)$ & $(1,1,1/3,1/2)$ & $1$ & 16 & \hyperref[lem:amgm]{Pair} \\
18 & $(0,2/3,2/3,1,1,1)$ & $(1,0,1/6,2/3)$ & $1$ & 16 & \hyperref[prop:interval]{Interval} \\
19 & $(0,4/5,11/10,1,1,1)$ & $(1,11/10,1/5,2/5)$ & $1$ & 16 & \hyperref[lem:amgm]{Pair} \\
20 & $(0,1/3,3/4,2/5,7/10,1)$ & $(1/5,1/6,1/10,2/15)$ & $1/5$ & 16 & \hyperref[lem:amgm]{Pair} \\
21 & $(0,1,6/5,4/3,1,5/6)$ & $(1,9/10,1/10,1/5)$ & $1/2$ & 16 & \hyperref[lem:amgm]{Pair} \\
22 & $(0,1,6/5,4/3,1,5/6)$ & $(1,37/30,1/10,8/15)$ & $1$ & 16 & \hyperref[lem:amgm]{Weighted} \\
23 & $(0,17/20,17/15,1,1,1/2)$ & $(1/2,17/30,2/15,3/20)$ & $1/2$ & 16 & \hyperref[lem:amgm]{Pair} \\
24 & $(0,1,1,1,6/5,1/2)$ & $(9/10,1/2,1/10,1/5)$ & $1/2$ & 16 & \hyperref[lem:amgm]{Pair} \\
25 & $(0,17/20,7/5,1,1,1/2)$ & $(1/2,17/15,2/15,3/20)$ & $1/2$ & 16 & \hyperref[lem:amgm]{Weighted} \\
26 & $(0,3/5,6/5,1,1,1/2)$ & $(1/2,3/10,1/10,1/5)$ & $1/2$ & 16 & \hyperref[lem:amgm]{Pair} \\
27 & $(0,1/2,1/2,1,1,1)$ & $(1,0,1/2,1/2)$ & $1$ & 12 & \hyperref[lem:amgm]{Weighted} \\
\midrule
\multicolumn{4}{@{}l}{Total} & 482 & \\\bottomrule
\end{tabular*}
\end{table}

\section{Verifying the sign of the first Lyapunov coefficient}\label{app:sign}

Appendix~\ref{app:polynomial} proves the sign identity \eqref{eq:signidentity}. Appendices~\ref{app:quadratic} and~\ref{app:newton} verify the sign of $l_1$ at the roots of a quadratic section of $R$ and along a curve in $\mathcal H$, respectively. Appendices~\ref{app:local} and~\ref{app:positivity} give the regional tests used in Section~\ref{sec:bernstein} and the methods for checking the resulting polynomial inequalities.

\subsection{Proof of the polynomial sign identity}\label{app:polynomial}

Fix a compatible pair $(\N,\Y)$ with $d_Q>0$. Recall that $K_\mu=\iu\diag(\mu)-Q$ and that $\widehat j$ omits index $j$ in both $\mu_{\widehat j}$ and $Q[\widehat j]$.

\begin{lemma}\label{lem:adjnonzero}
For every $\mu\in\pos^4$, all diagonal entries of $\operatorname{adj}(K_\mu)$ are nonzero.
\end{lemma}
\begin{proof}
If the $j$th diagonal entry vanished, the matrix $\diag(\mu_{\widehat j})^{-1}Q[\widehat j]$ would have eigenvalues $\pm\iu$. Since $\delta_i=-q_{ii}>0$, its trace is $-\sum_{i\ne j}\delta_i/\mu_i<0$. Its characteristic polynomial would therefore be $(\zeta^2+1)(\zeta+\sum_{i\ne j}\delta_i/\mu_i)$, whose second Hurwitz determinant is zero.

On the other hand, the coefficient of $\zeta$ is $1$, so some second-order principal minor is positive. In the three-dimensional version of \eqref{eq:d2} this minor gives a strictly positive term and all other terms are nonnegative by Lemma~\ref{lem:structure}. This contradicts the vanishing of the second Hurwitz determinant.
\end{proof}

Fix $\mu\in\mathcal Z_1$ and $j\in\{1,2,3,4\}$. Recall from Section~\ref{sec:signpoly} that $f(\mu)=g(\mu)=0$ and that $q^{(j)},\ell^{(j)}$ are column $j$ and row $j$ of $\operatorname{adj}(K_\mu)$. In \eqref{eq:l1adj} take $h=\mu^{-1}$, $\omega=1$, $q_0=q^{(j)}$ and $\ell_0=\ell^{(j)}\diag(\mu)$.

Since $\iu$ is a simple root of $p_\mu$, the adjugate has rank one. Lemma~\ref{lem:adjnonzero} gives $q_j^{(j)}\ne0$, so $\operatorname{adj}(K_\mu)=q^{(j)}\ell^{(j)}/q_j^{(j)}$. Differentiating \eqref{eq:polyp} at $\zeta=\iu$ gives
\[
 p_\mu'(\iu)=\operatorname{tr}\!\left(\operatorname{adj}(K_\mu)\diag(\mu)\right)
 =\frac{\ell_0 q_0}{q_j^{(j)}}.
\]
Using $d_1=d_3$ and $d_2=d_4+d_Q$ from \eqref{eq:fg}, we obtain
\begin{equation}\label{eq:pprime}
 \ell_0 q_0=q_j^{(j)}p_\mu'(\iu)=q_j^{(j)}D_1,\qquad
 \det(2\iu\diag(\mu)-Q)=p_\mu(2\iu)=D_2.
\end{equation}
Both $D_1$ and $D_2$ are nonzero since $\iu$ is simple and $2\iu$ is not a root of $p_\mu$.

Recall that $\mathcal G(q_0)$ is the bracket in \eqref{eq:l1} at $q_0$. At $h=\mu^{-1}$ we have $A=\diag(\mu)^{-1}Q$, $B=\diag(\mu)^{-1}B_0$ and $C=\diag(\mu)^{-1}C_0$. Since $\det(-Q)=d_Q$ in dimension four, the definitions of $E_0,E_2$ in Section~\ref{sec:signpoly} give
\[
 \begin{aligned}
 A^{-1}B&=Q^{-1}B_0=-\frac{E_0B_0}{d_Q},\\
 (2\iu I-A)^{-1}B&=(2\iu\diag(\mu)-Q)^{-1}B_0=\frac{E_2B_0}{D_2}.
 \end{aligned}
\]
The minus sign in $Q^{-1}=-E_0/d_Q$ accounts for the positive coefficient of $M_1$ below. The factor $\diag(\mu)$ in $\ell_0$ cancels the outer $\diag(\mu)^{-1}$ in each term. Thus
\[
 \ell_0\mathcal G(q_0)
 =\ell^{(j)}\left(M_0+\frac{2M_1}{d_Q}+\frac{M_2}{D_2}\right)
 =\frac{L}{d_QD_2}.
\]
Substituting this expression and \eqref{eq:pprime} into \eqref{eq:l1adj} and recalling that $H=D_1D_2q_j^{(j)}$, we obtain
\[
 l_1(\mu^{-1})=\frac{1}{2\|q^{(j)}\|^2}\Rea\!\left(\frac{L}{d_QH}\right)
 =\frac{S_j(\mu)}{2d_Q\|q^{(j)}\|^2|H|^2},
\]
where the last equality follows from \eqref{eq:signS}. The denominator is strictly positive, proving \eqref{eq:signidentity}.

After substituting $\mu_j=n_*/d_*$, multiplication by $d_*^3$ clears denominators in $S_j$ without changing its sign. Indeed, $d_*>0$ and Section~\ref{sec:signpoly} gives
\begin{equation}\label{eq:degreeS}
 \deg_{\mu_j}S_j\le3.
\end{equation}

\subsection{Both criticalities on a single quadratic section}\label{app:quadratic}

We return to the quadratic section of $R$ for class $39{,}082$ in Section~\ref{sec:newton} and verify that $l_1$ has opposite signs at its two roots. The representative is
\[
 \N=\begin{pmatrix}
 -1&-1&0&0&1\\
 0&0&0&1&-1\\
 0&1&-1&0&0\\
 0&1&1&-1&0
 \end{pmatrix},\qquad
 \Y=\begin{pmatrix}
 1&1&0&0&0\\
 1&1&1&0&1\\
 1&0&1&0&0\\
 1&0&0&1&0
 \end{pmatrix}.
\]
The primitive positive kernel vector is $r=(1,1,1,2,2)^\top$ and $d_Q=4$. Take $j=1$ and $(x,y,z)=(\mu_2,\mu_4,\mu_3)$, with $x=1/8$ and $y=1/32$ as in Section~\ref{sec:newton}. To clear the constant denominators in \eqref{eq:resultantR}, put $R_*(z)=256^2 R_0(1/8,1/32,z)$. Let $\mu(z)$ denote the vector obtained by solving $g=0$ for $\mu_1$. By \eqref{eq:fg} and the identity $R_0=g_1f-f_1g$,
\[
 256g(\mu)=304+510z-(1+80z)\mu_1,\qquad
 f(\mu(z))=-\frac{R_*(z)}{256(1+80z)}.
\]
Indeed, $g_1=-(1+80z)/256$ and $R_*(z)=256^2g_1 f(\mu(z))$ since $g(\mu(z))=0$. The simpler recovery formula of Section~\ref{sec:signpoly} gives $256n_*=304+510z$ and $256d_*=1+80z$. Hence $\mu_1=n_*/d_*>0$ for $z>0$. Substitution yields $R_*(z)=14850z^2-40992z+23299$.

We use the rational bounds $z_b=400273/500000$ and $1$ both to isolate the roots and to test the sign of the remainder below. Direct evaluation gives
\[
 R_*(4/5)=47/5,\quad R_*(z_b)=-\frac{21224887}{5000000000},\quad
 R_*(1)=-2843,\quad R_*(2)=715.
\]
The two roots $z_-<z_+$ therefore satisfy $4/5<z_-<z_b<1<z_+<2$. Both are simple and admissible, so the transversality criterion in Section~\ref{sec:signpoly} gives a transverse Hopf point at each root.

By \eqref{eq:degreeS}, $(1+80z)^3S_1(\mu(z))$ is a polynomial. Let $\mathcal L(z)$ be its remainder modulo $R_*$. Here we omit the factor $\sigma$ used for $L_*$ in Proposition~\ref{prop:pseudorem}, so $\mathcal L$ has the sign of $S_1$ at each root. Direct calculation gives
\[
 138158<\mathcal L(z_b)<138159,\qquad
 -12063444354<\mathcal L(1)<-12063444353.
\]
Thus the affine function $\mathcal L$ is strictly decreasing with $\mathcal L(z_-)>\mathcal L(z_b)>0$ and $\mathcal L(z_+)<\mathcal L(1)<0$. By \eqref{eq:signidentity} the smaller root gives a subcritical bifurcation and the larger a supercritical one.

\subsection{Leading terms and cancellation in constrained Newton expansions}\label{app:newton}

Recall from Proposition~\ref{prop:newton} that $h_i=u_i(\varepsilon)\varepsilon^{-\gamma_i}$ with $u_i(0)=u_{i,0}$ and only $u_k$ varying. For $\gamma_\mu=\Lambda\one-2\gamma$ and $\omega_{\mathrm{sc}}(\varepsilon)=\varepsilon^{\Lambda/2}\omega(\varepsilon)$, the vector $\mu_0$ of leading coefficients has entries $\mu_{i,0}=\omega_{\mathrm{sc}}(0)/u_{i,0}$.

\Needspace*{7\baselineskip}
We first illustrate how a nonzero value of the initial form of $S_j$ at $\mu_0$ certifies the opposite criticality along the curve in Proposition~\ref{prop:newton}.

\begin{example}\label{ex:newton}
For class $670$ take
 \[
 \N=\begin{pmatrix}-1&-1&0&1&1\\-1&0&0&0&1\\-1&0&1&0&0\\0&-1&1&-1&1\end{pmatrix},\qquad
 \Y=\begin{pmatrix}1&1&1&0&0\\1&0&0&1&0\\1&0&0&0&0\\1&1&0&1&0\end{pmatrix}.
 \]
 Recall from \eqref{eq:hurwitz} that $\Delta$ and $\Delta_2$ are the third and second Hurwitz determinants. For $h=(\theta,24,6,1)^\top$, the univariate section of $\Delta$ is $G(\theta)=\theta(29568\theta^2+414336\theta-18432)$. At its unique positive root, the interval test of Section~\ref{sec:l1witness} gives $-0.056107034<l_1<-0.056107033$.

To look for a positive value of $l_1$, let $h_1$ tend to zero and $h_2$ to infinity with $\gamma=(-3,1,0,0)^\top$. The relevant initial forms are
 \[
 \operatorname{in}_\gamma\Delta=h_1h_2^3h_4(3h_4-h_3),\qquad
 \operatorname{in}_\gamma b_1=h_2,\qquad
 \operatorname{in}_\gamma\Delta_2=h_2^2h_4,
 \]
 and $d_Q=2$. With $k=3$ and $u_0=(1,1,3,1)^\top$, the curve has the form $h=(\varepsilon^3,\varepsilon^{-1},u_3(\varepsilon),1)^\top$. Since $\partial_{u_3}\Delta_{\mathrm{sc}}(0,3)=-1$, Proposition~\ref{prop:newton} gives a curve in $\mathcal H$ with $u_3(0)=3$.

\Needspace{7\baselineskip}
Here $\Lambda=-3$ and $\gamma_\mu=(3,-5,-3,-3)^\top$. At $u_0$, the leading coefficients of $b_1$, $b_4=d_Q\Pi(h)$ and $\Delta_2$ are $1,6,1$, respectively. Hence $\omega_{\mathrm{sc}}(0)=\sqrt6$. For $j=1$, \eqref{eq:signS} gives
 \begin{align*}
 \operatorname{in}_{\gamma_\mu} S_1={}&-1728\mu_3^2\mu_4-6336\mu_1\mu_3^3\mu_4+6528\mu_3^3\\
 &-1536\mu_1\mu_3^4+3456\mu_1^2\mu_3^4\mu_4 .
 \end{align*}
Its weighted degree is $-9$. Substituting $\mu_0=\sqrt6\,(1,1,1/3,1)^\top$ gives $(\operatorname{in}_{\gamma_\mu}S_1)(\mu_0)=384\sqrt6>0$. Thus $l_1>0$ for small $\varepsilon>0$, proving that both criticalities occur.
\end{example}

Now suppose $S_j\not\equiv0$ and $(\operatorname{in}_{\gamma_\mu}S_j)(\mu_0)=0$. The leading terms cancel, so we examine higher-order terms along the curve.

Recall the coefficient notation $[\mu^{\mathbf m}]S_j$ of Section~\ref{sec:newton}. Write $|\mathbf m|=\sum_i m_i$ and sum over the multi-indices with $[\mu^{\mathbf m}]S_j\ne0$. Substituting $\mu_i=\varepsilon^{-\gamma_{\mu,i}/2}\omega_{\mathrm{sc}}(\varepsilon)/u_i(\varepsilon)$ from the proof of Proposition~\ref{prop:newton} gives
 \begin{equation}\label{eq:NewtonSeries}
 \varepsilon^{\deg_{\gamma_\mu}(S_j)/2}S_j(\mu(\varepsilon))
 =\sum_{\mathbf m}\bigl([\mu^{\mathbf m}]S_j\bigr)\varepsilon^{(\deg_{\gamma_\mu}(S_j)-\gamma_\mu^\top\mathbf m)/2}
       \omega_{\mathrm{sc}}(\varepsilon)^{|\mathbf m|}\prod_i u_i(\varepsilon)^{-m_i}.
 \end{equation}
Substitute $u_k(\varepsilon)=\sum_{n\ge0}u_{k,n}\varepsilon^n$ into $\Delta_{\mathrm{sc}}(\varepsilon,u_k(\varepsilon))=0$, with $\Delta_{\mathrm{sc}}$ as in \eqref{eq:scaledDelta}. At order $n\ge1$, the coefficient of $u_{k,n}$ is $\partial_{u_k}\Delta_{\mathrm{sc}}(0,u_{k,0})$, which is nonzero by Proposition~\ref{prop:newton}. Thus
\begin{equation}\label{eq:implicitSeries}
 u_{k,n}=-\frac{[\varepsilon^n]\Delta_{\mathrm{sc}}(\varepsilon,\sum_{i=0}^{n-1}u_{k,i}\varepsilon^i)}{\partial_{u_k}\Delta_{\mathrm{sc}}(0,u_{k,0})},\qquad n\ge1.
\end{equation}
As a polynomial identity, $S_j(-\mu)=-S_j(\mu)$. Indeed, $d_3$ is odd and $d_4$ is even. Under $\mu\mapsto-\mu$, the adjugates and $D_2$ in Section~\ref{sec:signpoly} are conjugated, while $D_1$ becomes $-\overline{D_1}$. Thus $L$ becomes $\overline L$ and $H$ becomes $-\overline H$, proving the identity by \eqref{eq:signS}. Hence $|\mathbf m|$ is odd for every nonzero term in \eqref{eq:NewtonSeries}. For rational $u_0$, \eqref{eq:implicitSeries} and $\omega_{\mathrm{sc}}(\varepsilon)^2=\varepsilon^\Lambda b_1b_4/\Delta_2$ give rational series coefficients for $u_k$ and $\omega_{\mathrm{sc}}^2$. Dividing \eqref{eq:NewtonSeries} by $\omega_{\mathrm{sc}}(\varepsilon)>0$ preserves its sign and leaves only even powers of the scaled frequency. We can therefore test the first nonzero coefficient of the quotient, if any, by rational arithmetic.

\subsection{Regional tests for positivity and root exclusion}\label{app:local}

Recall from \eqref{eq:quadraticR} and \eqref{eq:pseudorem} that for fixed $x,y>0$ we have $R(z)=az^2+bz+c$ with $a>0$ and $L_*(z)=U+zV$. The admissible roots satisfy $z>0$ and $n_*>0$, where $n_*$ is the numerator of the recovered coordinate $\mu_j$. To test \eqref{eq:semialgebraic}, define
\begin{equation}\label{eq:auxsign}
 \mathcal A=2aU-bV,\qquad \mathcal P=aU^2-bUV+cV^2.
\end{equation}
For the real roots $z_-\le z_+$ of $R$, when they exist, Vieta's formulas give
\begin{equation}\label{eq:roottrace}
 L_*(z_-)+L_*(z_+)=\mathcal A/a,\qquad
 L_*(z_-)L_*(z_+)=\mathcal P/a.
\end{equation}

Some tests also use the boundary $n_*=0$. Recall from Section~\ref{sec:signpoly} that if $g=g_0+\mu_jg_1$ with $g_1<0$ throughout the positive orthant, we may take $(n_*,d_*)=(g_0,-g_1)$. In this case write $n_*=n_0(x,y)+n_1(x,y)z$ and put $z_0=-n_0/n_1$ when $n_1\ne0$.

\begin{proposition}\label{prop:localrules}
Fix $x,y>0$. Each of conditions~1--4 implies $L_*>0$ at every admissible root, and each of conditions~5 and~6 excludes admissible roots. Conditions involving $n_0,n_1$ assume $n_*=n_0+n_1z$.
 \begin{enumerate}
 \item $U,V\ge0$ with at least one strictly positive.
 \item $\mathcal A>0$ and $\mathcal P>0$.
 \item At least one of $c\le0$ and $b\ge0$ holds, and either $(\mathcal A>0,\ V\ge0)$ or $(V>0,\ \mathcal P<0)$.
 \item Either $n_1>0$, $V\ge0$ and $n_1U-n_0V\ge0$, with at least one of the latter two inequalities strict, or $n_1<0$, $U\ge0$ and $-n_1U+n_0V\ge0$, with at least one of the latter two inequalities strict.
 \item $b,c\ge0$, or $b^2-4ac<0$, or $n_0,n_1\le0$.
 \item At least one of $c\le0$ and $b\ge0$ holds, and either $n_1>0$, $n_0<0$, $R(z_0)\ge0$ or $n_1<0$, $n_0>0$, $R(z_0)\le0$.
 \end{enumerate}
\end{proposition}
\begin{proof}
In item~1 the conclusion follows from $z>0$. In item~2 the two real values in \eqref{eq:roottrace}, when they exist, have positive sum and product and hence are both positive.

For item~3, suppose a positive root exists. Either the product $c/a$ or the sum $-b/a$ of the roots is nonpositive. Thus the positive root is $z_+$ and $z_-\le0$. When $V\ge0$, the value of $L_*$ at the larger root is at least half the sum in \eqref{eq:roottrace}. This proves the claim if $\mathcal A>0$. When $V>0$ and $\mathcal P<0$, the two values have opposite signs and the larger root gives the positive value.

Item~4 uses the restriction $n_0+n_1z>0$. If $n_1>0$, then
\[
 n_1L_*(z)=(n_1U-n_0V)+V(n_0+n_1z)>0.
\]
If $n_1<0$, admissibility gives $0<z<n_0/(-n_1)$. The endpoint values of $L_*$ are $U$ and $(-n_1U+n_0V)/(-n_1)$. Both are nonnegative and at least one is positive, so the affine function is positive in the open interval.

In item~5 the three alternatives exclude a positive root of $R$, a real root of $R$ or a positive value of $n_*$, respectively.

In item~6 the boundary point $z_0$ is positive and $R(z_0)=(an_0^2-bn_0n_1+cn_1^2)/n_1^2$. If a positive root $z_+$ exists, the other root is nonpositive as in item~3. Thus $R(z_0)$ has the sign of $z_0-z_+$. When $n_1>0$, the inequality $R(z_0)\ge0$ forces $z_+\le z_0$. When $n_1<0$, the inequality $R(z_0)\le0$ forces $z_+\ge z_0$. Both alternatives contradict $n_0+n_1z_+>0$.
\end{proof}

For the general recovery formula in \eqref{eq:resultantR}, it suffices to prove $L_*>0$ at all positive roots of $R$. This stronger test uses only conditions independent of $n_0,n_1$.

Recall the substitution $y_{\mathrm T}=2xy/(1-2xy)$ for $xy<1/2$ in Example~\ref{ex:sonc}. For a general threshold $C_*>0$, use $x,y_{\mathrm T}>0$ on each open region and $x>0$ on the common boundary. The corresponding parametrizations are
\begin{equation}\label{eq:domainchange}
 y=\frac{C_*y_{\mathrm T}}{x(1+y_{\mathrm T})}\quad (xy<C_*),\qquad y=\frac{C_*+y_{\mathrm T}}{x}\quad (xy>C_*),\qquad y=\frac{C_*}x\quad(xy=C_*).
\end{equation}
Only the first substitution is needed if $b,c\ge0$ whenever $xy\ge C_*$, by item~5. The same holds if $n_0\le0$ and $n_1$ is a positive constant multiple of $C_*-xy$, since $n_*>0$ then forces $xy<C_*$.

\subsection{Bernstein bounds and inequalities for circuit polynomials}\label{app:positivity}

Clearing the positive denominators in \eqref{eq:domainchange} gives polynomial inequalities in $x,y_{\mathrm T}>0$ on each open region. On the common boundary, substitute $y=C_*/x$ directly in the original inequalities, retaining any factors that vanish there. The resulting tests are univariate in $x$.

Let $P(x,y_{\mathrm T})$ have degrees at most $d_x,d_y$ in its two variables, respectively. For $0\le i\le d$, let $\mathsf B_{i,d}(\zeta)=\binom di\zeta^i(1-\zeta)^{d-i}$ denote the $i$th Bernstein basis polynomial of degree $d$~\cite{TG}. The coordinates $x_{\mathrm B}=x/(1+x)$ and $y_{\mathrm B}=y_{\mathrm T}/(1+y_{\mathrm T})$ map the positive quadrant onto the open unit square. As in Section~\ref{sec:newton}, $[x^iy_{\mathrm T}^j]P$ denotes the coefficient of $x^iy_{\mathrm T}^j$ in $P$. Clearing denominators gives the tensor-product Bernstein representation
\begin{align}
 & (1-x_{\mathrm B})^{d_x}(1-y_{\mathrm B})^{d_y}P\left(\frac{x_{\mathrm B}}{1-x_{\mathrm B}},\frac{y_{\mathrm B}}{1-y_{\mathrm B}}\right)\nonumber\\
 &\qquad=\sum_{i=0}^{d_x}\sum_{j=0}^{d_y} \frac{[x^iy_{\mathrm T}^j]P}{\binom{d_x}i\binom{d_y}j}\mathsf B_{i,d_x}(x_{\mathrm B})\mathsf B_{j,d_y}(y_{\mathrm B}).\label{eq:bern}
\end{align}

The basis functions are positive in the open square and sum to one. Thus nonnegative coefficients with at least one positive entry imply strict positivity there.

If this test is inconclusive, bisect the square and, as needed, the resulting rectangles. Apply the de Casteljau recurrence~\cite{TG} to each coefficient row or column in the chosen direction. From each list form the next by averaging every pair of adjacent entries until a single entry remains. The first entries of all lists, starting with the original list, give the coefficients on the first half. The last entries in reverse order give those on the second half.

Apply Proposition~\ref{prop:localrules} on each resulting rectangle. For strict positivity, check shared edges by the univariate coefficient test and included vertices by direct evaluation. The boundary of the original square is excluded.

The polynomials $C_U,C_V$ in \eqref{eq:shortsonc} are circuit polynomials with two positive terms. Recall from Appendix~\ref{app:amgm} that $\boldsymbol{\zeta}^\alpha=\prod_i\zeta_i^{\alpha_i}$. Here we take $\boldsymbol{\zeta}=(x,y_{\mathrm T})^\top$ on an open region. In general, let $\alpha^{(i)}\in\mathbb Z_{\ge0}^d$ be affinely independent and $\beta=\sum_i\pi_i\alpha^{(i)}\in\mathbb Z_{\ge0}^d$, with $\pi_i>0$ and $\sum_i\pi_i=1$. For $a_i,b_*>0$, weighted AM--GM gives the following criterion for a \emph{circuit polynomial}.
\begin{equation}\label{eq:circuit}
 \sum_i a_i\boldsymbol{\zeta}^{\alpha^{(i)}}-b_*\boldsymbol{\zeta}^\beta\ge0\quad(\boldsymbol{\zeta}\in\pos^d)
 \quad\text{if}\quad b_*\le\prod_i(a_i/\pi_i)^{\pi_i}.
\end{equation}
Replacing each variable by its square makes all outer exponents even. The bound on $b_*$ is then the circuit number in the nonnegativity criterion of~\cite{IdW}. For rational coefficients and weights, we verify the bound in \eqref{eq:circuit} exactly as in Appendix~\ref{app:amgm} by raising both sides to a common denominator of the weights. A nonzero remainder with nonnegative coefficients after subtraction of the circuit polynomials proves strict positivity.

\begingroup
\renewcommand{\refname}{REFERENCES}

\endgroup

\begin{thebibliography}{99}
\urlstyle{same}
\setlength{\itemindent}{-15pt}
\parshape 1 \dimexpr\leftmargin+15pt\relax \dimexpr\linewidth-15pt\relax
\setlength{\itemsep}{1pt plus .2pt minus .9pt}
\raggedright
\bibitem{Bosc}
\textsc{M.~Banaji},
\emph{Inheritance of oscillation in chemical reaction networks},
Appl. Math. Comput., 325 (2018), \mbox{pp.~191--209}.

\bibitem{BB}
\textsc{M.~Banaji and B.~Boros},
\emph{The smallest bimolecular mass action reaction networks admitting Andronov--Hopf bifurcation},
Nonlinearity, 36 (2023), \mbox{pp.~1398--1433}.

\bibitem{BBHplanar}
\textsc{M.~Banaji, B.~Boros, and J.~Hofbauer},
\emph{Bifurcations in planar, quadratic mass-action networks with few reactions and low molecularity},
Nonlinear Dyn., 112 (2024), \mbox{pp.~21425--21448}.

\bibitem{BBHinherit}
\textsc{M.~Banaji, B.~Boros, and J.~Hofbauer},
\emph{The inheritance of local bifurcations in mass action networks},
J. Nonlinear Sci., 35 (2025), 72.

\bibitem{Clarke}
\textsc{B.~L.~Clarke},
\emph{Stability of complex reaction networks},
Adv. Chem. Phys., 43 (1980), \mbox{pp.~1--215}.

\bibitem{CFM}
\textsc{C.~Conradi, E.~Feliu, and M.~Mincheva},
\emph{On the existence of Hopf bifurcations in the sequential and distributive double phosphorylation cycle},
Math. Biosci. Eng., 17 (2020), \mbox{pp.~494--513}.

\bibitem{CFMW}
\textsc{C.~Conradi, E.~Feliu, M.~Mincheva, and C.~Wiuf},
\emph{Identifying parameter regions for multistationarity},
PLOS Comput. Biol., 13 (2017), e1005751.

\bibitem{Errami}
\textsc{H.~Errami, M.~Eiswirth, D.~Grigoriev, W.~M.~Seiler, T.~Sturm, and A.~Weber},
\emph{Detection of Hopf bifurcations in chemical reaction networks using convex coordinates},
J. Comput. Phys., 291 (2015), \mbox{pp.~279--302}.

\bibitem{Feinberg}
\textsc{M.~Feinberg},
\emph{Foundations of Chemical Reaction Network Theory},
Appl. Math. Sci. 202, Springer, Cham, Switzerland, 2019.

\bibitem{GL}
\textsc{M.~Golubitsky and W.~F.~Langford},
\emph{Classification and unfoldings of degenerate Hopf bifurcations},
J. Differential Equations, 41 (1981), \mbox{pp.~375--415}.

\bibitem{Goodwin}
\textsc{B.~C.~Goodwin},
\emph{Oscillatory behavior in enzymatic control processes},
Adv. Enzyme Regul., 3 (1965), \mbox{pp.~425--437}.

\bibitem{Had}
\textsc{J.~Hadamard},
\emph{R\'esolution d'une question relative aux d\'eterminants},
Bull. Sci. Math. (2), 17 (1893), \mbox{pp.~240--246}.

\bibitem{Hilioti}
\textsc{Z.~Hilioti, W.~Sabbagh, Jr., S.~Paliwal, A.~Bergmann, M.~D.~Goncalves, L.~Bardwell, and A.~Levchenko},
\emph{Oscillatory phosphorylation of yeast Fus3 MAP kinase controls periodic gene expression and morphogenesis},
Curr. Biol., 18 (2008), \mbox{pp.~1700--1706}.

\bibitem{Hopf}
\textsc{E.~Hopf},
\emph{Abzweigung einer periodischen L\"osung von einer station\"aren L\"osung eines Differentialsystems},
Ber. Math.-Phys. Kl. S\"achs. Akad. Wiss. Leipzig, 94 (1942), \mbox{pp.~3--22}.

\bibitem{HJ}
\textsc{F.~Horn and R.~Jackson},
\emph{General mass action kinetics},
Arch. Rational Mech. Anal., 47 (1972), \mbox{pp.~81--116}.

\bibitem{IdW}
\textsc{S.~Iliman and T.~de Wolff},
\emph{Amoebas, nonnegative polynomials and sums of squares supported on circuits},
Res. Math. Sci., 3 (2016), 9.

\bibitem{JT}
\textsc{Y.~Jiao and X.~Tang},
\emph{Determining the equivalence of small zero-one reaction networks},
J. Symbolic Comput., 141 (2027), 102643.

\bibitem{Kuz}
\textsc{Y.~A.~Kuznetsov},
\emph{Elements of Applied Bifurcation Theory},
3rd ed., Appl. Math. Sci. 112, Springer, New York, 2004.

\bibitem{Liu}
\textsc{W.~M.~Liu},
\emph{Criterion of Hopf bifurcations without using eigenvalues},
J. Math. Anal. Appl., 182 (1994), \mbox{pp.~250--256}.

\bibitem{Moore}
\textsc{R.~E.~Moore, R.~B.~Kearfott, and M.~J.~Cloud},
\emph{Introduction to Interval Analysis},
SIAM, Philadelphia, 2009.

\bibitem{OSTT}
\textsc{N.~Obatake, A.~Shiu, X.~Tang, and A.~Torres},
\emph{Oscillations and bistability in a model of ERK regulation},
J. Math. Biol., 79 (2019), \mbox{pp.~1515--1549}.

\bibitem{Qiao}
\textsc{L.~Qiao, R.~B.~Nachbar, I.~G.~Kevrekidis, and S.~Y.~Shvartsman},
\emph{Bistability and oscillations in the Huang--Ferrell model of MAPK signaling},
PLOS Comput. Biol., 3 (2007), e184.

\bibitem{TW}
\textsc{X.~Tang and K.~Wang},
\emph{Hopf bifurcations of reaction networks with zero-one stoichiometric coefficients},
SIAM J. Appl. Dyn. Syst., 22 (2023), \mbox{pp.~2459--2489}.

\bibitem{TWZ}
\textsc{X.~Tang, Y.~Wang, and J.~Zhang},
\emph{Degeneracy of two-dimensional zero-one reaction networks with up to three species},
J. Syst. Sci. Complex., 39 (2026), \mbox{pp.~1881--1900}.

\bibitem{TelekFeliu}
\textsc{M.~L.~Telek and E.~Feliu},
\emph{Topological descriptors of the parameter region of multistationarity: Deciding upon connectivity},
PLOS Comput. Biol., 19 (2023), e1010970.

\bibitem{TG}
\textsc{J.~Titi and J.~Garloff},
\emph{Matrix methods for the tensorial Bernstein form},
Appl. Math. Comput., 346 (2019), \mbox{pp.~254--271}.

\bibitem{vLW}
\textsc{J.~H.~van Lint and R.~M.~Wilson},
\emph{A Course in Combinatorics},
2nd ed., Cambridge University Press, Cambridge, 2001.

\bibitem{Yang}
\textsc{X.~Yang},
\emph{Generalized form of Hurwitz--Routh criterion and Hopf bifurcation of higher order},
Appl. Math. Lett., 15 (2002), \mbox{pp.~615--621}.
\end{thebibliography}
\end{document}